\documentclass[reqno,oneside,11pt]{amsart}
\usepackage[T1]{fontenc}
\usepackage[utf8]{inputenc}
\usepackage[a4paper,margin=1in]{geometry}
\usepackage{lmodern}
\usepackage{amssymb,mathtools,mathrsfs}
\usepackage{microtype}
\usepackage{enumitem}
\usepackage{xcolor}
\usepackage{booktabs,array}
\usepackage{tikz}
\usepackage{tikz-cd}
\usepackage{mahjong}
\usepackage{needspace}

\newcommand\bttdefscheme[4]{\expandafter\def\csname bttscheme:#1\endcsname{%
  \definecolor{linkref}{RGB}{#2}\definecolor{linkcite}{RGB}{#3}%
  \definecolor{linkurl}{RGB}{#4}}}
\bttdefscheme{blue}          {0,0,166}    {0,0,166}     {0,0,166}
\bttdefscheme{navy-burgundy} {0,51,102}   {128,0,32}    {0,51,102}
\bttdefscheme{classic}       {0,0,179}    {0,115,0}     {153,0,153}
\bttdefscheme{teal-rust}     {0,105,110}  {165,60,15}   {0,105,110}
\bttdefscheme{okabe-ito}     {0,95,160}   {180,70,0}    {0,95,160}
\bttdefscheme{forest-plum}   {0,100,60}   {110,40,120}  {0,100,60}
\bttdefscheme{maroon}        {140,20,40}  {140,20,40}   {140,20,40}
\bttdefscheme{ink}           {30,40,90}   {30,40,90}    {30,40,90}
\providecommand\bttlinkscheme{navy-burgundy}
\csname bttscheme:\bttlinkscheme\endcsname
\ifdefined\bttprint
  \definecolor{linkref}{gray}{0}\colorlet{linkcite}{linkref}%
  \colorlet{linkurl}{linkref}
\fi
\usepackage[unicode,colorlinks=true,linkcolor=linkref,citecolor=linkcite,%
            urlcolor=linkurl,bookmarksdepth=3]{hyperref}
\usepackage[capitalize,nameinlink,noabbrev]{cleveref}

\allowdisplaybreaks[2]
\setlist[enumerate,1]{label=\textup{(\roman*)}}
\numberwithin{equation}{section}

\theoremstyle{plain}
\newtheorem{theorem}{Theorem}[section]
\newtheorem{lemma}[theorem]{Lemma}
\newtheorem{proposition}[theorem]{Proposition}
\newtheorem{corollary}[theorem]{Corollary}

\theoremstyle{definition}
\newtheorem{definition}[theorem]{Definition}

\newtheorem{example}[theorem]{Example}
\theoremstyle{remark}
\newtheorem{remark}[theorem]{Remark}

\crefname{construction}{Construction}{Constructions}
\crefname{question}{Question}{Questions}
\crefname{conjecture}{Conjecture}{Conjectures}
\crefname{notation}{Notation}{Notation}

\theoremstyle{plain}
\newtheorem{maintheorem}{Theorem}

\crefname{maintheorem}{Theorem}{Theorems}
\newtheorem{maincorollary}[maintheorem]{Corollary}
\crefname{maincorollary}{Corollary}{Corollaries}
\AddToHook{env/lemma/begin}{\crefalias{theorem}{lemma}}
\AddToHook{env/proposition/begin}{\crefalias{theorem}{proposition}}
\AddToHook{env/corollary/begin}{\crefalias{theorem}{corollary}}
\AddToHook{env/conjecture/begin}{\crefalias{theorem}{conjecture}}
\AddToHook{env/definition/begin}{\crefalias{theorem}{definition}}
\AddToHook{env/question/begin}{\crefalias{theorem}{question}}
\AddToHook{env/construction/begin}{\crefalias{theorem}{construction}}
\AddToHook{env/example/begin}{\crefalias{theorem}{example}}
\AddToHook{env/remark/begin}{\crefalias{theorem}{remark}}
\AddToHook{env/notation/begin}{\crefalias{theorem}{notation}}
\AddToHook{env/maincorollary/begin}{\crefalias{maintheorem}{maincorollary}}

\DeclareFontFamily{U}{rsfs}{\skewchar\font127 }
\DeclareFontShape{U}{rsfs}{m}{n}{<-> rsfs10}{}

\usepackage[backend=biber,citestyle=numeric-comp,bibstyle=numeric,
            sorting=nyt,maxcitenames=2,mincitenames=1,maxbibnames=99,
            giveninits=true,uniquename=false,uniquelist=false,
            date=year,url=false,doi=false,eprint=true,isbn=false,
            sortcites=true]{biblatex}
\DeclareSourcemap{\maps[datatype=bibtex]{%
  \map{\step[fieldset=shorthand,null]}%
  \map{\pertype{book}\pertype{incollection}\pertype{inproceedings}%
       \step[fieldsource=series,final]%
       \step[fieldsource=volume,fieldtarget=number]}}}

\renewcommand*{\intitlepunct}{\addspace}
\DefineBibliographyStrings{english}{byeditor={edited by}}
\renewbibmacro{in:}{%
  \ifentrytype{article}{}{\printtext{\bibstring{in}\intitlepunct}}}
\DeclareFieldFormat[article]{volume}{\mkbibbold{#1}}
\DeclareFieldFormat[article]{pages}{#1}
\renewbibmacro*{volume+number+eid}{%
  \printfield{volume}\setunit*{\addcolon}\printfield{number}%
  \setunit{\addcomma\space}\printfield{eid}}
\renewbibmacro*{publisher+location+date}{%
  \printlist{publisher}\setunit*{\addcomma\space}%
  \printlist{location}\setunit*{\addcomma\space}%
  \usebibmacro{date}\newunit}
\renewbibmacro*{series+number}{%
  \printfield{series}\setunit*{\addspace}\printfield{number}\newunit}
\newbibmacro{doilink}[1]{%
  \iffieldundef{doi}
    {\iffieldundef{url}{#1}{\href{\thefield{url}}{#1}}}
    {\href{https://doi.org/\thefield{doi}}{#1}}}
\DeclareFieldFormat{title}{\usebibmacro{doilink}{\mkbibemph{#1}}}
\DeclareFieldFormat[article,incollection,inproceedings,misc]{title}%
  {\usebibmacro{doilink}{\mkbibquote{#1\isdot}}}
\AtEveryBibitem{\ifentrytype{article}{\clearfield{eprint}}{}}
\renewbibmacro*{note+pages}{\printfield{pages}\newunit\printfield{note}}
\DeclareFieldFormat{extradate}{\mknumalph{#1}}

\DeclareMathOperator{\gr}{gr}
\DeclareMathOperator{\ob}{ob}
\DeclareMathOperator{\Pic}{Pic}
\DeclareMathOperator{\Def}{Def}\DeclareMathOperator{\Map}{Map}
\DeclareMathOperator{\per}{per}
\DeclareMathOperator{\Der}{Der}
\DeclareMathOperator{\Fun}{Fun}\DeclareMathOperator{\Mod}{Mod}
\DeclareMathOperator{\Perf}{Perf}\DeclareMathOperator{\Shv}{Shv}
\DeclareMathOperator{\Tot}{Tot}\DeclareMathOperator{\fib}{fib}
\DeclareMathOperator{\cofib}{cofib}\DeclareMathOperator{\Ext}{Ext}
\DeclareMathOperator{\Tor}{Tor}\DeclareMathOperator{\Hom}{Hom}
\DeclareMathOperator{\Spec}{Spec}\DeclareMathOperator{\Spf}{Spf}
\DeclareMathOperator{\im}{im}\DeclareMathOperator{\Pf}{Pf}
\DeclareMathOperator{\Art}{Art}\DeclareMathOperator{\PDArt}{PDArt}
\DeclareMathOperator{\und}{und}\DeclareMathOperator{\AnCAlg}{AnCAlg}
\DeclareMathOperator{\FMP}{FMP}

\DeclareMathOperator{\comp}{comp}
\newcommand{\rH}{\mathrm H}\newcommand{\HD}{\mathrm{HD}}
\newcommand{\cA}{\mathcal A}\newcommand{\cB}{\mathcal B}

\newcommand{\cE}{\mathcal E}

\newcommand{\cI}{\mathcal I}
\newcommand{\cK}{\mathcal K}\newcommand{\cL}{\mathcal L}
\newcommand{\cM}{\mathcal M}
\newcommand{\cO}{\mathcal O}

\newcommand{\cV}{\mathcal V}
\newcommand{\cX}{\mathcal X}
\newcommand{\cY}{\mathcal Y}
\newcommand{\sA}{\mathscr A}

\newcommand{\sF}{\mathscr F}
\newcommand{\sG}{\mathscr G}

\newcommand{\sS}{\mathscr S}

\newcommand{\fX}{\mathfrak X}
\newcommand{\balpha}{\boldsymbol\alpha}\newcommand{\sel}{\mathrm{sel}}
\newcommand{\et}{\mathrm{\acute et}}
\newcommand{\crys}{\mathrm{crys}}\newcommand{\dR}{\mathrm{dR}}
\newcommand{\pd}{\mathrm{pd}}\newcommand{\cl}{\mathrm{cl}}
\newcommand{\an}{\mathrm{an}}\newcommand{\tors}{\mathrm{tors}}
\newcommand{\RG}{R\Gamma}\newcommand{\HH}{\mathbb H}
\newcommand{\LT}{\mathbin{\otimes}^{\mathbf L}}
\newcommand{\RHom}{R\!\operatorname{Hom}}
\newcommand{\RshHom}{R\mathcal{H}\!om}
\newcommand{\mi}{\mathfrak m}
\newcommand{\TT}{\mathbb T}
\newcommand{\FX}{\Def_X}
\newcommand{\FA}{\mathscr{F}_\alpha}
\newcommand{\PR}{{\mathscr{P}_\alpha^r}}
\newcommand{\iso}{\xrightarrow{\sim}}\newcommand{\into}{\hookrightarrow}
\newcommand{\surj}{\twoheadrightarrow}\newcommand{\kk}{\overline{k}}
\newcommand{\LdR}{\mathrm{dR}^{\mathrm{der}}}
\DeclareRobustCommand{\JC}{\mahjong[2.2ex]{6z}}

\usepackage[indent]{parskip}
\title[BTT theorems via crystalline periods of forms]{Bogomolov--Tian--Todorov theorems via crystalline periods of differential forms}
\author{Haitao Zou}
\address{School of Mathematics and Statistics, Wuhan University, 430072 Wuhan, China}
\address{Fakult\"at f\"ur Mathematik, Universit\"at Bielefeld,
  33501 Bielefeld, Germany}
\email{haitao.zou@whu.edu.cn}
\date{December, 2026}
\hypersetup{pdftitle={Bogomolov-Tian-Todorov theorems via crystalline periods of differential forms},pdfauthor={Haitao Zou}}
\begin{document}
\begin{abstract}
We prove Bogomolov--Tian--Todorov theorems for smooth proper varieties over perfect fields of positive characteristic using differential forms whose contractions jointly detect obstructions.
Numerical Hodge--de Rham degeneration and crystalline torsion-freeness one degree above each form ensure unobstructed deformations over the Witt vectors and formal smoothness of forgetting the forms.
This refines Brantner--Taelman's Calabi--Yau theorem and gives a symplectic criterion involving only degree three.
We give criteria for projective lifts and construct two symplectic varieties with degree-three crystalline torsion and opposite deformation behaviour.
\end{abstract}
\maketitle
\setcounter{tocdepth}{1}
\tableofcontents
\section{Introduction}\label{sec:statements}
The Bogomolov--Tian--Todorov theorem asserts that a compact K\"ahler manifold $X$ with trivial canonical bundle has unobstructed deformations, even though $\rH^2(X,T_X)$ need not vanish.
Bogomolov proved the symplectic case \cite{Bogomolov}, and Tian and Todorov proved the general case \cite{Tian,Todorov}.
Contraction with a volume form makes obstructions visible in de Rham cohomology, where Hodge theory forces them to vanish.
In positive characteristic this argument meets an essential obstruction: a closed form determines a de Rham class on the special fibre, but this class need not lift across a mixed-characteristic extension.
Non-liftable varieties with trivial canonical bundle show that additional hypotheses are necessary \cite{Hirokado,CvS}.

Brantner--Taelman resolve this difficulty for Calabi--Yau varieties whose Hodge--de Rham spectral sequence degenerates and whose crystalline cohomology is torsion-free \cite[Theorem~A]{BT}.
Their animated crystalline period map and divided-power bootstrapping provide the framework for this paper.
We prove a criterion whose hypotheses are tailored to the forms that detect obstructions.
For a two-form, both cohomological conditions concern degree three, regardless of the dimension.
For a volume form on a $d$-fold, we use the Hodge equality in degree $d+1$ and crystalline torsion-freeness in the middle degree $d$.
Several forms may detect obstructions jointly even when none does so individually.
The hypotheses concern only the special fibre, even at $p=2$.

Crystalline torsion can give rise to actual obstructions even for symplectic varieties admitting a projective symplectic lift over the Witt vectors (\cref{thm:main-obstructed-fourfold}).

\subsection{The main criterion}
Let $k$ be a perfect field of characteristic $p>0$, $W=W(k)$ its ring of Witt vectors, $W_n=W/p^nW$, and $K=W[1/p]$.
Unless otherwise stated, $X/k$ is smooth, proper and geometrically connected of dimension $d\geq1$.
Write $\Omega_X^a=\Omega_{X/k}^a$, $\omega_X=\Omega_X^d$, $T_X=(\Omega_X^1)^\vee$ and $h^b(X,\cE)=\dim_k\rH^b(X,\cE)$.
We denote by $\Def_{X/W}$ the functor of isomorphism classes of marked deformations over local Artinian $W$-algebras with residue field $k$, and similarly for pairs and tuples.
A marking identifies the special fibre with the given object.
A deformation functor is \emph{unobstructed} if it takes surjections to surjections.
For an integer $n$, we consider the numerical equality
\begin{equation*}\label{eq:HDn}
 \dim_k \rH^n_{\dR}(X/k)
 =\sum_{a+b=n}\dim_k \rH^b(X,\Omega_X^a),\tag{$\HD_n$}
\end{equation*}
which holds for every $n$ if the Hodge--de Rham spectral sequence of $X$ degenerates at $E_1$.
Fix differential forms $\balpha=(\alpha_1,\ldots,\alpha_s)$ with $\alpha_j\in \rH^0(X,\Omega_X^{r_j})$ and $1\leq r_j\leq d$.
Contraction with these forms defines the joint contraction map on obstructions
\begin{equation*}\label{eq:joint-H2-contraction}
 \rH^2(X,T_X)\longrightarrow
 \bigoplus_{j=1}^s \rH^2(X,\Omega_X^{r_j-1}),
 \qquad v\longmapsto(\iota_v\alpha_j)_j. \tag{\JC}
\end{equation*}
When the forms are closed, a deformation of $(X,\balpha)$ is a deformation of $X$ together with closed relative lifts of all the forms.

\begin{maintheorem}\label{thm:main-tuple}
Assume that \eqref{eq:joint-H2-contraction} is injective and that, for every $j$, $(\HD_{r_j+1})$ holds and $\rH^{r_j+1}_{\crys}(X/W)$ is torsion-free.
Then all the $\alpha_j$ are closed, and the following hold.
\begin{enumerate}[leftmargin=*]
      \item The deformation functors of $X$ and of $(X,\balpha)$ are unobstructed over $W$.
      \item The morphism $\Def_{(X,\balpha)/W} \to \Def_{X/W}$ forgetting the forms is formally smooth on discrete Artinian $W$-algebras.
\end{enumerate}
\end{maintheorem}

In particular, given a deformation with forms over $A$ and a marked lift of its underlying variety across $A'\surj A$, the forms lift to \emph{that} variety.
Taking $A=k$ shows that every Artinian deformation of $X$ carries lifts of $\balpha$.
Geometric connectedness is unnecessary in \cref{thm:main-tuple}.

\subsection{Volume and symplectic forms}
A nowhere-vanishing top form induces an isomorphism $T_X\simeq\Omega_X^{d-1}$, and integral crystalline duality shows that $\rH^d_{\crys}(X/W)$ is torsion-free if and only if $\rH^{d+1}_{\crys}(X/W)$ is.
Applying \cref{thm:main-tuple} gives the following degree-wise criteria for unobstructedness.
\begin{maincorollary}\label{thm:main-volume}
Suppose that $\omega_X\simeq\cO_X$, that $(\HD_{d+1})$ holds, and that $\rH^d_{\crys}(X/W)$ is torsion-free.
Fix a nowhere-vanishing top form $\eta$.
Then the deformation functors of $X$ and of $(X,\eta)$ are unobstructed over $W$, and forgetting the volume form is formally smooth on discrete Artinian bases. \footnote{Takamatsu also obtains \cref{thm:main-volume} by different methods \cite[Proposition~2.11]{Tep26}.}
\end{maincorollary}

\begin{maincorollary}\label{thm:main-symplectic}
Let $\sigma\in \rH^0(X,\Omega_X^2)$ have invertible contraction map $\iota_\sigma:T_X\iso\Omega_X^1$.
Assume that $(\HD_3)$ holds and that $\rH^3_{\crys}(X/W)$ is torsion-free.
Then $\sigma$ is closed, the deformation functors of $X$ and of $(X,\sigma)$ are unobstructed over $W$, and forgetting the form is formally smooth on discrete Artinian bases.
\end{maincorollary}

\Cref{thm:main-tuple} also applies beyond these two settings: for instance, \cref{rem:quartics} treats a product of plane quartics, whose canonical bundle is ample and whose obstruction space $\rH^2(X,T_X)$ is nonzero.

\subsection{Projective lifts and algebraization}\label{sec:projective-statements}
To obtain a projective $W$-scheme from compatible formal lifts, one must also extend an ample line bundle.
For a line bundle $L$ on $X$, put $c_1^{\mathrm H}(L)=d\log(L)\in \rH^1(X,\Omega_X^1)$ and define
\begin{equation}\label{eq:polarization-map}
 \lambda_L:\rH^1(X,T_X)\longrightarrow \rH^2(X,\cO_X),
 \qquad \xi\longmapsto\xi\lrcorner c_1^{\mathrm H}(L).
\end{equation}

\begin{maintheorem}\label{thm:polarized-lift}
Assume the hypotheses of \cref{thm:main-tuple}, and let $L$ be an ample line bundle on $X$ for which \eqref{eq:polarization-map} is surjective.
Then the deformation functors of $(X,L)$ and $(X,\balpha,L)$ are unobstructed over $W$.
In particular, there is a smooth projective $W$-scheme lifting $X$, together with a relatively ample lift of $L$ and closed relative lifts of all the $\alpha_j$.
\end{maintheorem}

In \cref{sec:algebraization} we vary the geometric lift to cancel the obstruction to lifting $L$.
If $\rH^2(X,\cO_X)=0$, every compatible formal lift algebraizes with the chosen $L$ (\cref{prop:algebraization}).
For a prescribed formal lift we also give a crystalline Chern-class criterion independent of \cref{thm:main-tuple} (\cref{thm:fixed-algebraization}).
In particular, every smooth proper formal lift algebraizes projectively if $\omega_X$ or its inverse is ample.
A projective lift may exist even when $\lambda_L$ fails to be surjective.
In forthcoming work we give more readily verifiable criteria for unobstructed polarized deformations of primitive symplectic varieties.

\subsection{Crystalline torsion and actual obstructions}
The following example shows that the torsion hypothesis in \cref{thm:main-symplectic} cannot simply be dropped.
\begin{maintheorem}\label{thm:main-obstructed-fourfold}
Let $k=\overline{\mathbb F}_3$ and $W=W(k)$.
There exists a smooth projective symplectic fourfold $(Y,\sigma_Y)$ over $k$ whose Hodge--de Rham spectral sequence degenerates at $E_1$ and for which
\[
 \rH^3_{\crys}(Y/W)_{\tors}\simeq(W/3)^{\oplus6}.
\]
Both $\Def_{Y/W}$ and $\Def_{(Y,\sigma_Y)/W}$ are obstructed, although $(Y,\sigma_Y)$ admits a smooth projective symplectic lift over $W$.
\end{maintheorem}

Since $\sigma_Y\wedge\sigma_Y$ trivializes $\omega_Y$, this answers the question in \cite[Remark~1.1]{BT} in characteristic three.
Here Calabi--Yau means that $\omega_Y$ is trivial, and $Y$ has nonzero intermediate coherent cohomology \eqref{eq:torsion-fourfold-hodge}.
Zock addresses the same question using a bielliptic surface in characteristic two \cite{Zock}.

\Cref{prop:torsion-obstructed-fourfold} realizes three independent geometric obstruction directions by a coherent Bockstein.
In contrast, \cref{prop:torsion-unobstructed-sixfold} gives an unobstructed smooth projective symplectic sixfold with nonzero degree-three crystalline torsion.
Both examples are free cyclic quotients of ordinary abelian varieties, and neither is irreducible symplectic.

The period problem is obstructed in both examples.
Indeed, for a closed $r$-form its classical truncation is unobstructed exactly when $\rH^{r+1}_{\crys}(X/W)$ is torsion-free (\cref{prop:linear-period-hull,prop:target-smooth}).
For a symplectic pair, the actual obstructions across divided-power elementary extensions lie in a canonical subspace of the complete obstruction space.
Vanishing of this subspace gives a criterion allowing some degree-three torsion (\cref{sec:selective}).

\subsection{Outline of the proof}\label{sec:outline}
For a closed $r$-form $\alpha$, let $\FA$ be the space-valued formal moduli problem of deformations of $X$ carrying a closed lift of $\alpha$.
The period problem $\PR$ parametrizes lifts of the point determined by $\alpha$ to marked maps $A[-r]\to\RG_{\crys}(X/W)\LT_W A$; its definition \eqref{eq:period-def} requires no chosen integral period or rank-one direct summand.

Crystalline invariance gives a natural period map $\FA\to\PR$ on animated divided-power bases.
The Kaledin--Verbitsky complex computes the tangent object of $\FA$ (\cref{lem:pair-tangent}).
Using divided-power envelopes of the diagonal, we identify the derivative with contraction by $\alpha$ on vector fields and the filtered inclusion on forms.
When
\begin{equation}\label{eq:nondeg}
 \iota_\alpha:T_X\iso\Omega_X^{r-1},
\end{equation}
which happens precisely for volume and symplectic forms (\cref{rem:contraction-rank}), the derivative is simply $\RG(X,F^{r-1}\Omega_X^\bullet)[r]\to\RG(X,\Omega_X^\bullet)[r]$.
The calculation on shifted square-zero tests also identifies the map on complete obstruction spaces.

The equality $(\HD_{r+1})$ makes the relevant filtered maps strict, so injectivity of the joint contraction \eqref{eq:joint-H2-contraction} detects the complete obstruction of a tuple.
On the target, universal coefficients show that degree-$r$ period classes lift whenever $\rH^{r+1}_{\crys}(X/W)$ is torsion-free.
Brantner--Taelman's bootstrapping theorem \cite[Proposition~7.8]{BT} then extends the conclusion from divided-power elementary extensions to all Artinian extensions.
At $p=2$ this step requires an initial $W_2$-point: Achinger--Suh's description of the conjugate differential \cite[Theorem~1.3 and Corollary~4.4]{AS} supplies a geometric $W_2$-lift, and a filtered Bockstein argument lifts the forms to it using only the hypotheses of the theorem.
\subsection{Relation with earlier work}\label{sec:comparison}
In characteristic zero, Iacono--Manetti give an algebraic proof of unobstructedness for smooth projective varieties with trivial canonical bundle over an algebraically closed field \cite[Theorem~6.2 and Corollary~6.5]{IM}.
Their Theorem~6.4 uses the Cartan homotopy and Hodge degeneration to place obstructions in the kernel of contraction against the cohomology of the canonical bundle.
A volume form makes this test injective, and they also prove homotopy abelianity.
\Cref{thm:main-tuple} uses only joint detection on $\rH^2(X,T_X)$ and gives relative lifting of the forms.

Under an admissibility condition on every infinitesimal deformation, Kaledin--Verbitsky classify deformations of a smooth complex algebraic symplectic manifold by periods in the formal completion of $\HH^2(X,F^1\Omega_X^\bullet)$ at the class of the form \cite[Definitions~2.1 and~2.4, Theorem~2.6]{KV}.
The same truncation occurs in our symplectic tangent complex $\RG(X,F^1\Omega_X^\bullet)[2]$.
Our special-fibre conditions give smoothness. Classification would also require control of the tangent fibre, including infinitesimal automorphisms.

Brantner--Taelman's period map records $\RG_{\crys}(X/W)\LT_W A\to\RG(Y,\cO_Y)$, with fibre the first Hodge step \cite[Definition~6.13]{BT}.
Their Theorem~7.16 replaces global torsion-freeness by a splitting $\RG_{\crys}(X/W)\simeq M\oplus N$ lifting the quotient $\RG(X,\cO_X)$, torsion-freeness of $\pi_0\Map_{\Mod_W}(N,M)$ and obstruction detection hypotheses \cite[Remark~7.17]{BT}.
At $p=2$ it requires a $W_2$-lift, supplied by their Theorem~7.18 under the hypotheses of their Theorem~A.
Our period map records a specified map from $A[-r]$ with its marking \eqref{eq:period-def}, placing the integral condition in degree $r+1$.
For its derivative see \cref{lem:pd-cartan,thm:tangent} and compare \cite[Theorem~6.18]{BT}.
We construct the initial tuple lift in \cref{sec:char-two}.

\subsection*{Conventions}
Deformations are unpolarized unless a line bundle is specified.
We use $\FX$, $\FA$ and $\PR$ for the space-valued deformation problems of varieties, pairs and periods.
The superscript $\cl$ denotes classical truncation, so $\FX^{\cl}=\Def_{X/W}$.
We write $\HH$ for hypercohomology.
\subsection*{Acknowledgement}
The author thanks Lie Fu, Zhiyuan Li and Teppei Takamatsu for helpful discussions and comments.
\subsection*{AI declaration}
The author drafted the paper in October 2026.
ChatGPT Pro assisted with the literature survey, in particular with the work of Kaledin and Verbitsky \cite{KV}, and with preliminary deformation calculations.
ChatGPT 6 Astra and ChatGPT 6.1 Sol helped derive the divided-power Cartan formula in \cref{lem:pd-cartan}.
ChatGPT produced the fourfold and sixfold in \cref{prop:torsion-obstructed-fourfold,prop:torsion-unobstructed-sixfold} and assisted with the exposition and proof simplifications.
Claude Code assisted with proofreading, organization and notation.
\newpage

\section{Preliminaries on formal deformation theory}\label{sec:formal}
We follow \cite[\S\S2--4, 6.1, 7.3--7.4]{BT}, with the tangent fibre convention of \cite[Remark~3.11]{BT}.

\subsection{Conventions and animated algebras}
Write $\sS$ for spaces, $\mathsf C^\simeq$ for the core of an $\infty$-category $\mathsf C$, and $\Map$ for mapping spaces.
All limits are homotopy limits. In particular a point of $\fib_b(E\to B)$ includes a path to $b$, which in our deformation problems records the marking \cite[\S\S1.2, 4.2]{HTT}.
For an animated algebra $A$, let $\Mod_A$ be its stable $\infty$-category of modules and $\Perf(A)$ the full subcategory of perfect modules.
We use cohomological shifts $\rH^j(M[s])=\rH^{j+s}(M)$ and $\pi_iM=\rH^{-i}(M)$.
The underlying infinite loop space is denoted $\Omega^\infty M$, so
\begin{equation}\label{eq:mapping-space-degrees}
 \begin{gathered}
 \Map_{\Mod_A}(A[-r],M)\simeq\Omega^\infty(M[r]),\\
 \pi_i\Map_{\Mod_A}(A[-r],M)=\rH^{r-i}(M)\quad(i\geq0).
 \end{gathered}
\end{equation}

Tensor products in $\Mod_A$ are derived, indicated by $\LT$ when needed. Unadorned tensor products of discrete modules are ordinary.
Tensoring is exact and $\Omega^\infty$ preserves limits \cite[\S1.1]{HA}.
For decreasing filtrations we write $\gr_F^aD=\cofib(F^{a+1}D\to F^aD)$.

We write $\AnCAlg_W$ for animated commutative $W$-algebras, obtained from simplicial commutative $W$-algebras by inverting weak equivalences \cite[\S2.2]{BT}.
In positive characteristic this differs from the category of connective $\mathbb E_\infty$-$W$-algebras.
Following \cite[Definition~3.1]{BT}, let $\Art_W^{\an}$ be the $\infty$-category of augmented animated $W$-algebras $A\to k$ such that $\pi_0A$ is local Artinian with residue field $k$ and $\bigoplus_{i\geq0}\pi_iA$ has finite length over $\pi_0A$.
Write $\Art_W$ for the ordinary category of its discrete objects; for $A\in\Art_W$, let $\mi_A$ denote its maximal ideal.
For finite-dimensional $V$ over $k$ and $n\geq0$, $k\oplus V[n]$ denotes the split square-zero algebra over $k$ with its induced $W$-structure.
For a map $R\to B$ of animated algebras and a connective $B$-module $M$,
\[
 \Der_R(B,M)=\Map_{(\AnCAlg_R)_{/B}}(B,B\oplus M)
 \simeq\Map_{\Mod_B}(L_{B/R},M).
\]
We use transitivity, derived base change, the identification $L_{B/R}\simeq\Omega^1_{B/R}$ for smooth maps of discrete algebras, and the sheaf version of the derivation formula \cite[Corollary~2.18 and Propositions~2.19--2.20, 2.31]{BT}.

\subsection{Formal moduli problems and tangent objects}
\begin{definition}\label{def:fmp}
A functor $\sF:\Art_W^{\an}\to\sS$ is a \emph{formal moduli problem} if $\sF(k)$ is contractible and the natural map
\[
 \sF(B\times_A D)\longrightarrow \sF(B)\times_{\sF(A)}\sF(D)
\]
is an equivalence whenever $B\to A\leftarrow D$ is surjective on $\pi_0$ on both sides.
We denote the resulting $\infty$-category by $\FMP_W$.
For such a functor, its classical truncation is $\sF^{\cl}(A)=\pi_0\sF(A)$ for $A\in\Art_W$.
\end{definition}
This infinitesimal cohesiveness also holds if only one map is surjective on $\pi_0$, and $\sF^{\cl}$ is a deformation functor \cite[Lemma~3.7]{BT}.
The marking at $k$ does not imply existence of lifts.

The tangent object $\TT_{\sF}\in\Mod_k$ is characterized on all shifted tests by natural equivalences of pointed spaces \cite[Remark~3.11]{BT}
\begin{equation}\label{eq:tangent-convention}
 \begin{aligned}
 \sF(k\oplus V[n])&\simeq\Omega^\infty(\TT_{\sF}\otimes_k V[n]),\\
 \pi_i\sF(k\oplus V[n])&=\rH^{n-i}(\TT_{\sF}\otimes_k V)\qquad(i,n\geq0).
 \end{aligned}
\end{equation}
The basepoints come from the splittings, and the equivalences respect the deloopings induced by $k\oplus V[n]\simeq k\times_{k\oplus V[n+1]}k$.
Degrees $-1,0,1$ of $\TT_{\sF}$ record infinitesimal automorphisms, tangent vectors and complete obstructions, respectively.
A given natural transformation is an equivalence if and only if it is so on all shifted tests \cite[Proposition~3.9]{BT}.
An abstract equivalence of tangent objects need not lift to such a transformation.

\subsection{Elementary extensions and complete obstructions}
An \emph{elementary} (or small) extension $A'\surj A$ in $\Art_W$ has kernel $I$ annihilated by $\mi_{A'}$, so $I^2=0$ and $I$ is a finite-dimensional $k$-vector space.
By \cite[Lemma~3.3]{BT}, the extension is classified by a map $\kappa:A\to k\oplus I[1]$ in a homotopy pullback
\begin{equation}\label{eq:extension-square}
\begin{tikzcd}[column sep=large]
 A'\ar[r]\ar[d]&A\ar[d,"\kappa"]\\
 k\ar[r]&k\oplus I[1].
\end{tikzcd}
\end{equation}
The lower map is the zero section.
Equivalently, the extension class is represented by an $A$-linear map $L_{A/W}\to I[1]$, where $A$ acts on $I$ through $k$.
The $W$-structure on $\kappa$ retains mixed-characteristic extension classes: $L_{k/W}\simeq k[1]$, and the nonsplit extension $W_2(k)\surj k$ gives a nonzero element of $\pi_0\Map_{\Mod_k}(L_{k/W},k[1])\simeq k$.

For $\sF\in\FMP_W$ and $x\in \sF(A)$, applying $\sF$ to \eqref{eq:extension-square} identifies the marked lift space with
\begin{equation}\label{eq:lift-space}
 \fib_x(\sF(A')\to \sF(A))\simeq
 \operatorname{Path}_{\sF(k\oplus I[1])}(\sF(\kappa)(x),0).
\end{equation}
The obstruction is the component of $\sF(\kappa)(x)$, namely
\begin{equation}\label{eq:ob-class}
 \ob_{\sF}(x;A'/A)=[\sF(\kappa)(x)]\in\pi_0\sF(k\oplus I[1])
       =\rH^1(\TT_{\sF})\otimes_k I.
\end{equation}
A lift of $x$ over $A'$ exists exactly when $\ob_{\sF}(x;A'/A) $ vanishes.
Once a marked lift is chosen, the lift space is identified with $\Omega^\infty(\TT_{\sF}\otimes_k I)$; its components form a torsor under $\rH^0(\TT_{\sF})\otimes_k I$, and its relative automorphisms are $\rH^{-1}(\TT_{\sF})\otimes_k I$ \cite[\S3.3]{BT}.

These constructions are natural in $\sF$.
In particular, a transformation $f:\sF\to\sG$ carries $\ob_{\sF}(x;A'/A)$ to $\ob_{\sG}(f(x);A'/A)$ by the induced map on $\rH^1$, and gives a compatible map of marked lift spaces.
Every surjection in $\Art_W$ factors into elementary extensions \cite[Corollary~3.4]{BT}.
Hence $\sF^{\cl}$ is unobstructed exactly when all its obstruction classes vanish \cite[Proposition~3.14]{BT}.

\begin{lemma}\label{lem:hull}
Let $f\colon \sF\to \sG$ be a morphism of space-valued formal moduli problems over $W$.
If $\sF^{\cl}$ is unobstructed and $\rH^0(\TT_{\sF})\to \rH^0(\TT_{\sG})$ is surjective, then for every surjection of discrete Artinian bases $A'\surj A$ the map
\[
 \sF(A')\longrightarrow \sF(A)\times^h_{\sG(A)}\sG(A')
\]
is surjective on connected components.
In particular, $f$ is formally smooth on discrete bases, and $\sG^{\cl}$ is unobstructed.
\end{lemma}
\begin{proof}
For an elementary extension with kernel $I$, fix $(x,y',\gamma)$ in the displayed pullback, where $\gamma:f(x)\simeq y'|_A$.
The marked lift space of $x$ is nonempty by unobstructedness.
By \eqref{eq:lift-space}, its components and those of the lift space of $f(x)$ are torsors under $\rH^0(\TT_{\sF})\otimes_k I$ and $\rH^0(\TT_{\sG})\otimes_k I$.
Functoriality and tangent surjectivity give a lift mapping to $y'$ compatibly with $\gamma$.
Factorization proves the general case.
Taking $A=k$ gives surjectivity on components over each $A'$.
Lifting a preimage now proves unobstructedness of $\sG^{\cl}$.
Compare \cite[\href{https://stacks.math.columbia.edu/tag/0E3R}{Tag~0E3R}]{stacks-project}.
\end{proof}
\subsection{Divided-power bases and tangent tests}
Give $W$ its canonical divided powers on $pW$.
Animated divided-power rings are generated from divided-power polynomial rings by sifted colimits \cite[Definition~4.4]{BT}.
Let $\PDArt_W^{\an}$ be the $\infty$-category of animated divided-power $W$-algebras whose divided-power reduction is $k$ and whose underlying augmented algebra belongs to $\Art_W^{\an}$ \cite[Definition~6.1]{BT}.
A divided-power formal moduli problem satisfies \cref{def:fmp} with pullbacks taken in this $\infty$-category \cite[Definition~6.2]{BT}.
The forgetful functor $\und$ preserves limits, so $\sF|_{\pd}:=\sF\circ\und$ is a divided-power formal moduli problem for every $\sF\in\FMP_W$ \cite[Corollary~4.7 and Lemma~6.3]{BT}.

For a connective perfect $k$-module $V$, the divided-power square-zero algebra $k\oplus^{\pd}V$ has underlying animated algebra $k\oplus V$ \cite[Definition~4.32 and \S6.3]{BT}.
Consequently $\sF|_{\pd}$ has the same tangent object as $\sF$, with the same shifted tests and degree conventions.
Restriction to divided-power bases should not be confused with deforming sheaves of divided-power rings; the two problems are related by the induced divided-power construction of \cite[Construction~6.8]{BT}.

A discrete divided-power extension $A'\surj A$ with kernel $I$ is elementary when \cite[Definition~7.7]{BT}
\begin{equation}\label{eq:pd-elementary}
 \mi_{A'}I=0,\qquad \gamma_m(I)=0\quad(m\geq2).
\end{equation}
By \cite[Proposition~7.15]{BT}, its classifying square \eqref{eq:extension-square} exists in $\PDArt_W^{\an}$ with target $k\oplus^{\pd}I[1]$.
Thus the same complete obstruction and lift-space descriptions apply to the restricted problems $\sF|_{\pd}$, using their divided-power square-zero tests.

The following result passes from these tests to all Artinian extensions \cite[Proposition~7.8]{BT}.
\begin{lemma}[Brantner--Taelman]\label{thm:BT}
Assume that $k$ is infinite.
Let $G:\Art_W\to\operatorname{Set}$ be a deformation functor with finite-dimensional tangent space.
Suppose $G(A')\to G(A)$ is surjective for every divided-power elementary extension.
If $p=2$, suppose also that $G(W_2(k))\neq\varnothing$.
Then $G$ is unobstructed.
\end{lemma}
Its mixed-characteristic truncated divided-power test rings detect equations in a hull, whereas testing only divided-power $k$-algebras would not suffice.
At $p=2$, the extension $W_2(k)\surj k$ is not elementary in the sense of \eqref{eq:pd-elementary}, because $\gamma_2(2)=2\pmod4$.
This is why \cref{thm:BT} has a separate initial-lift hypothesis.

\subsection{Geometric deformations}
Fix the small Zariski site of a $k$-scheme $X$. Set $\mathsf D=\Shv(X,\AnCAlg)$ and $\mathsf D_A=\mathsf D_{c(A)/}$, with $c(A)$ the constant sheaf.
We use the marked-fibre description of \cite[Construction~3.22 and Remark~3.23]{BT}:
\begin{equation}\label{eq:geometric-core-fibre}
 \FX(A)\simeq\fib_{\cO_X}\left(
 \mathsf{D}_A^{\simeq}
 \xrightarrow{k\LT_A(-)}
 \mathsf{D}_k^{\simeq}\right).
\end{equation}
Indeed, transport of $c(A)\to\cB$ along $A\to A'$ is the pushout $A'\LT_A\cB$ in sheaves.
Thus a cocartesian arrow over $A\to k$ to $(k,\cO_X)$ amounts to a specified equivalence $\beta:k\LT_A\cB\iso\cO_X$.
A path between $(\cB,\beta)$ and $(\cB',\beta')$ includes an equivalence $u:\cB\iso\cB'$ over $A$ and a homotopy $\beta'\circ(k\LT_Au)\simeq\beta$.
Associativity of pushouts transports the marking under base change.
In particular the marking is part of the data even when a lift of the underlying algebra is fixed.

By \cite[Proposition~3.25, Corollaries~3.32 and~3.35]{BT}, $\FX$ is a formal moduli problem and for quasi-compact quasi-separated $X$ describes flat derived deformations.
For smooth proper $X/k$ and discrete $A\in\Art_W$, this gives the usual groupoid of marked smooth proper lifts, hence $\FX^{\cl}=\Def_{X/W}$.
\begin{proposition}\label{prop:geometric-tangent}
For smooth separated $X$ of finite type over $k$ there are equivalences, natural under restriction to opens,
\begin{equation}\label{eq:tangent-X}
 \TT_{\FX}\simeq\RG(X,\RshHom_{\cO_X}(L_{X/k},\cO_X))[1]
 \simeq\RG(X,T_X)[1].
\end{equation}
If $X$ is proper, the automorphism, tangent and complete obstruction spaces $\rH^i(X,T_X)$ for $i=0,1,2$ are finite-dimensional.
\end{proposition}
\begin{proof}
Write $\Mod(X,\cO_X)$ for sheaves of $\cO_X$-modules.
By \cite[Corollary~3.26 and Remark~3.27]{BT} and adjunction,
\[
 \begin{aligned}
 \FX(k\oplus V[n])
 &\simeq\Map_{\Mod(X,\cO_X)}(L_{X/k},\cO_X\otimes_k V[n+1])\\
 &\simeq\Omega^\infty(\RG(X,T_X)[1]\otimes_k V[n]).
 \end{aligned}
\]
Indeed, $L_{X/k}\simeq\Omega_X^1$ is finite locally free and tensoring with $V[n]$ commutes with derived global sections by finite dimensionality of $V$.
The calculation respects restriction, coefficient maps and deloopings, giving \eqref{eq:tangent-X} by \eqref{eq:tangent-convention}.
Properness gives finiteness.
\end{proof}
\subsection{Descent}\label{sec:descent}
Let $U_\bullet\to X$ be the \v Cech nerve of a finite affine Zariski cover.
Descent for sheaves of animated algebras and their equivalences gives
\begin{equation}\label{eq:descent-def}
 \FX(A)\simeq
 \Tot_{[q]\in\Delta}\Def_{U_q}(A).
\end{equation}
The limit retains overlap equivalences and all their higher compatibilities.
We explain how to use it for tangent objects.

\begin{lemma}\label{lem:tangent-limits}
Formal moduli problems are closed under small limits, and
$\TT_{\lim_q\sF_q}\simeq\lim_q\TT_{\sF_q}$ in $\Mod_k$.
In particular, for a cosimplicial diagram the tangent object of its totalization is the totalization of its tangent objects.
Totalization in $\Mod_k$ preserves cofibre sequences and their connecting maps.
\end{lemma}
\begin{proof}
Limits are computed objectwise and commute with the pullbacks of \cref{def:fmp}.
On shifted tests we have
\[
 (\lim_q\sF_q)(k\oplus V[n])
 \simeq\lim_q\Omega^\infty(\TT_{\sF_q}\otimes_k V[n])
 \simeq\Omega^\infty((\lim_q\TT_{\sF_q})\otimes_k V[n]).
\]
Both $\Omega^\infty$ and tensoring with the dualizable $V[n]$ preserve limits.
The equivalences respect coefficient maps and deloopings, proving the formula.
Totalization preserves finite limits and is therefore exact between stable $\infty$-categories \cite[Proposition~1.1.4.1]{HA}.
\end{proof}

For smooth separated $X$ of finite type, all finite intersections in the cover are affine.
On each such affine $U$, \cref{prop:geometric-tangent} gives $\TT_{\Def_U}\simeq\Gamma(U,T_U)[1]$, concentrated in degree $-1$.
The cotangent complex commutes with localization, so the equivalences respect restriction to the intersections. No finiteness of $\Gamma(U,T_U)$ over $k$ is needed.
Thus \eqref{eq:descent-def} yields
\[
 \TT_{\FX}\simeq\Tot_{[q]\in\Delta}\Gamma(U_q,T_{U_q})[1]
 \simeq\check C^\bullet(\{U_i\},T_X)[1]\simeq\RG(X,T_X)[1].
\]
Thus local infinitesimal automorphisms give the global tangent and obstruction spaces via double and triple overlaps. In the descent spectral sequence only the row of cohomological degree $-1$ survives.
Taking $\pi_0$ before totalization would lose this information.

\begin{remark}\label{rem:linearize-first}
For pairs, changes of local trivialization act on the form fibre (\cref{lem:pair-tangent}).
Totalization in spaces need not preserve homotopy quotients.
We first linearize this action and then totalize its cofibre sequence in $\Mod_k$.
This requires a coherent diagram of triangles and maps. Objectwise homotopies alone do not suffice.
In \cref{sec:tangent} the diagrams arise from morphisms of sheaf complexes and natural transformations on affine opens.
\end{remark}
\section{Deformations of closed forms and crystalline periods}\label{sec:forms}\label{sec:period}
Fix a smooth proper $k$-scheme $X$ of dimension $d$, an integer $r\geq1$, and a closed form $\alpha\in \rH^0(X,\Omega_X^r)$.
The pair and period problems are defined on all animated Artinian bases. Crystalline comparison relates them on divided-power bases.

\subsection{Relative de Rham complexes and closed forms}
For $A\in\Art_W^{\an}$ and $Y\in\FX(A)$, let $\LdR_{Y/A}$ denote the \emph{Hodge-filtered relative derived de Rham complex}, with derived $p$-completion understood.
We use Illusie's construction \cite[VIII, \S2.1]{IllusieCotangentII} in the polynomial-resolution form of \cite[Definition~2.1 and Remark~2.2]{Bhatt}: locally, we realize the de Rham complexes of a simplicial polynomial resolution, filtered by form degree $F^a\Omega^\bullet=\Omega^{\geq a}$.
We write
\[
 \begin{aligned}
 \RG_{\dR}(Y/A)&=\RG(Y,\LdR_{Y/A}),\\
 F^a\RG_{\dR}(Y/A)&=\RG(Y,F^a\LdR_{Y/A}).
 \end{aligned}
\]
Derived $p$-completion is taken at each filtration step \cite[Definition~8.1]{Bhatt} and is automatic here because $p$ is nilpotent in $\pi_0A$.
Hodge completion is a different operation \cite[Remark~2.6]{Bhatt}; it actually has no effect by the finite filtration proved below.

For the animated divided-power formulation and its compatibility with derived de Rham cohomology for animated rings, see \cite[Definition~4.31 and Lemma~4.32]{Mao}.
On a divided-power base $A$, the induced structure on $\cO_Y$ gives the same filtered complex \cite[Corollary~5.12]{BT}.

\begin{lemma}\label{lem:relative-de-rham}
The filtration on $\RG_{\dR}(Y/A)$ is finite, with $F^0\RG_{\dR}(Y/A)=\RG_{\dR}(Y/A)$ and $F^a\RG_{\dR}(Y/A)=0$ for $a>d$.
Its graded pieces, for $a\geq0$, are
\begin{equation}\label{eq:graded}
 \gr_F^a\RG_{\dR}(Y/A)\simeq
 \RG\bigl(Y,\Lambda^aL_{Y/A}\bigr)[-a].
\end{equation}
Here $\Lambda^a$ denotes the derived exterior power of the cotangent complex.
Every $F^a\RG_{\dR}(Y/A)$ is a perfect $A$-module, and for every $A\to B$ in $\Art_W^{\an}$, with $Y_B=Y\times_{\Spec A}\Spec B$ the derived base change, there is a natural equivalence
\begin{equation}\label{eq:filtered-basechange}
 B\LT_A F^a\RG_{\dR}(Y/A)\simeq F^a\RG_{\dR}(Y_B/B).
\end{equation}
For discrete $A$, the filtered complex is $\RG(Y,\Omega^\bullet_{Y/A})$ with its Hodge filtration $F^a\RG_{\dR}(Y/A)=\RG(Y,\Omega^{\geq a}_{Y/A})$.
\end{lemma}
\begin{proof}
The associated graded formula for the Hodge filtration is part of Illusie's construction; see \cite[\S1.2]{BeilinsonDerivedDR} and, for the animated formulation, \cite[Propositions~5.10 and~5.15]{BT}.
The deformation $Y/A$ is smooth and proper in the derived sense, and $L_{Y/A}$ is finite locally free of rank at most $d$.
The polynomial-resolution construction commutes with derived base change, including each Hodge step; see \cite[Proposition~2.7]{Bhatt} and \cite[Corollary~4.38]{Mao}.
Together with the smooth comparison modulo powers of $p$ \cite[Corollary~3.10]{Bhatt}, this identifies, on each affine open, the reduction of $F^a\LdR_{Y/A}$ with $F^a\Omega_X^\bullet=0$ for every $a>d$.
Tensoring with $k$ is conservative on all $A$-modules: the finite Postnikov tower of $A$ and composition series of its homotopy groups build $A$ from finitely many shifts and extensions of $k$ as an $A$-module.
Thus $M\LT_Ak=0$ implies $M\simeq M\LT_AA=0$.
Applying this to each $F^a\LdR_{Y/A}$, $a>d$, proves finiteness of the filtration before taking global sections.

The exterior powers of $L_{Y/A}$ are perfect, and their derived global sections are perfect and commute with derived base change by proper smooth pushforward.
Applying this to \eqref{eq:graded} and using the finite filtration proves perfectness and \eqref{eq:filtered-basechange}.
The identification for discrete $A$ is again \cite[Corollary~3.10]{Bhatt}; its applicability uses the nilpotence of $p$ on $A$.
\end{proof}

\begin{definition}\label{def:closed-space}
The space of closed relative $r$-forms of degree zero on $Y/A$ is
\begin{equation}\label{eq:closed-space}
 \begin{aligned}
 \sA^{r,\mathrm{closed}}(Y/A)
 &=\Map_{\Mod_A}\bigl(A[-r],F^r\RG_{\dR}(Y/A)\bigr)\\
 &\simeq\Omega^\infty\bigl(F^r\RG_{\dR}(Y/A)[r]\bigr).
 \end{aligned}
\end{equation}
\end{definition}
The degree-zero argument is suppressed in the notation.
This space is functorial in $Y/A$, including changes of animated base.
Projection to $\gr_F^r\RG_{\dR}(Y/A)$ gives its underlying-form map
\[
 \sA^{r,\mathrm{closed}}(Y/A)
 \longrightarrow\Omega^\infty\RG(Y,\Lambda^rL_{Y/A}).
\]
On animated bases, a point retains the homotopies expressing closedness, rather than only an underlying differential form.

\begin{lemma}\label{lem:classical-closed-forms}
If $A$ is discrete, then $\sA^{r,\mathrm{closed}}(Y/A)$ is discrete and its points are precisely
\[
 \ker\left(\rH^0(Y,\Omega^r_{Y/A})\xrightarrow{d}
                       \rH^0(Y,\Omega^{r+1}_{Y/A})\right).
\]
\end{lemma}
\begin{proof}
The complex $F^r\RG_{\dR}(Y/A)$ has no cohomology below degree $r$, and its degree-$r$ cohomology is the displayed kernel; apply \eqref{eq:mapping-space-degrees}.
\end{proof}

\subsection{The deformation problem of the pair}
For $Y\in\FX(A)$, its marking gives a reduction map $\sA^{r,\mathrm{closed}}(Y/A)\to \sA^{r,\mathrm{closed}}(X/k)$.
Define $\FA(A)$ as the total space over $\FX(A)$ whose fibre at $Y$ is
\begin{equation}\label{eq:pair-fibre}
 \fib_Y\bigl(\FA(A)\to\FX(A)\bigr)
 =\fib_\alpha\left(
 \sA^{r,\mathrm{closed}}(Y/A)\longrightarrow
 \sA^{r,\mathrm{closed}}(X/k)\right).
\end{equation}
Thus a point consists of a marked deformation $Y$, a closed form $\alpha_A$, and a path identifying its reduction with $\alpha$.
Marked equivalences of $Y$ transport the forms and their reduction paths.
The total space is formed by the Grothendieck construction \cite[\S2.2]{HTT}, which defines $\FA$ and its forgetful map to $\FX$ functorially.

\begin{proposition}\label{prop:pair-fmp}
The functor $\FA$ is a formal moduli problem satisfying Zariski homotopy descent.
On discrete bases it is the groupoid of marked pairs $(Y,\alpha_A)$, and
\begin{equation}\label{eq:pair-classical}
 \FA^{\cl}=\Def_{(X,\alpha)/W}.
\end{equation}
Its tangent object is perfect, and forgetting the form gives a natural equivalence
\begin{equation}\label{eq:pair-tangent-fibre}
 \fib\bigl(\TT_{\FA}\to\TT_{\FX}\bigr)
 \simeq F^r\RG_{\dR}(X/k)[r].
\end{equation}
In particular, $\FA^{\cl}$ is a deformation functor with finite-dimensional tangent space.
\end{proposition}
\begin{proof}
The value at $k$ is contractible.
Consider a pullback $B=B_1\times_{B_0}B_2$ as in \cref{def:fmp}.
By the formal moduli property of $\FX$, compatible geometric deformations glue to $Y/B$.
The coefficient fibre sequence
\[
 B\longrightarrow B_1\oplus B_2\longrightarrow B_0
\]
remains a fibre sequence after tensoring with $F^r\RG_{\dR}(Y/B)$.
By \eqref{eq:filtered-basechange}, the tensor product $F^r\RG_{\dR}(Y/B) \LT_B B_i$ is identified with the corresponding filtered de Rham complex of $Y_{B_i}/B_i$.
Applying the shift $[r]$, then $\Omega^\infty$, and taking the fibre at $\alpha$ proves the formal moduli axiom for \eqref{eq:pair-fibre}, and hence for the total spaces.
Sheaf descent for the filtered complexes, combined with \eqref{eq:descent-def}, gives the same assertion on a Zariski cover.

On discrete bases, \cref{lem:classical-closed-forms} gives \eqref{eq:pair-classical}, and \cite[Lemma~3.7]{BT} supplies the classical deformation-functor axioms.

For finite-dimensional $V$ and $n\geq0$, put $A=k\oplus V[n]$ and let $X_A$ be the constant deformation.
Its constant form $\alpha$ gives a basepoint, and \eqref{eq:filtered-basechange} identifies its marked form fibre with
\[
 \fib_{X_A}\bigl(\FA(A)\to\FX(A)\bigr)
 \simeq\Omega^\infty\bigl(F^r\RG_{\dR}(X/k)[r]\otimes_k V[n]\bigr).
\]
This is natural on all shifted tests, so it gives \eqref{eq:pair-tangent-fibre}.
The fibre is perfect by \cref{lem:relative-de-rham}, and $\TT_{\FX}\simeq\RG(X,T_X)[1]$ is perfect as $X$ is smooth proper, so $\TT_{\FA}$ is perfect.
\end{proof}

This gluing argument uses exactness in $\Mod_B$ and requires no flatness of individual relative Hodge cohomology groups.
When \eqref{eq:nondeg} holds on the special fibre, derived Nakayama gives the same property on every infinitesimal lift.
\subsection{The deformation problem of periods}
For $C\in\Perf(W)$ put $C_A=C\LT_W A$ and fix $c\in\Omega^\infty(C_k[r])$.
For $A\in\Art_W^{\an}$ define
\begin{equation}\label{eq:period-def}
 \mathscr P_{C,c}^r(A)=
 \fib_c\bigl(\Omega^\infty(C_A[r])\longrightarrow\Omega^\infty(C_k[r])\bigr).
\end{equation}
By \eqref{eq:mapping-space-degrees}, a point is a map $A[-r]\to C_A$ with a specified path from its reduction to $c$.
Even for discrete $A$ this path matters, since the period space can have higher homotopies.

We write $\PR=\mathscr P_{C,c_\alpha}^r$ for the perfect complex $C=\RG_{\crys}(X/W)$ with $C_k\simeq\RG_{\dR}(X/k)$ and the point
\[
 c_\alpha:\ k[-r]\xrightarrow{\alpha} F^r\RG_{\dR}(X/k)\longrightarrow C_k.
\]

\begin{proposition}\label{prop:period-fmp}
For any $C\in\Perf(W)$ and $c$ as above, $\mathscr P_{C,c}^r$ is a formal moduli problem with tangent object $C_k[r]$. In particular,
\begin{equation}\label{eq:tangent-period}
 \TT_{\PR}\simeq\RG_{\dR}(X/k)[r].
\end{equation}
\end{proposition}
\begin{proof}
The pullbacks in \cref{def:fmp} remain pullbacks of $W$-modules, since surjectivity on $\pi_0$ makes the latter connective.
Tensoring with $C[r]$, applying $\Omega^\infty$ and taking the fibre at $c$ preserve these pullbacks, and the value at $k$ is contractible.
Over $k\oplus V[n]$, translation by the split lift of $c$ identifies the fibre naturally with $\Omega^\infty(C_k[r]\otimes_k V[n])$.
This proves the tangent formula.
\end{proof}

\subsection{Hulls for the deformation problem of periods}\label{sec:linear}
Return to an arbitrary perfect $W$-complex $C$ and write $F_c=(\mathscr P_{C,c}^r)^{\cl}$.
We first relate lifting in $F_c$ to lifting the underlying cohomology class.
\begin{lemma}\label{lem:uct}
For a perfect $W$-complex $C$ and a discrete $W$-module $A$, there is a natural exact sequence
\begin{equation}\label{eq:uct}
 0\longrightarrow \rH^r(C)\otimes_W A
 \longrightarrow \rH^r(C\LT_W A)
 \longrightarrow\Tor_1^W(\rH^{r+1}(C),A)\longrightarrow0.
\end{equation}
If $\rH^{r+1}(C)$ is torsion-free, then $\rH^r(C\LT_W A)=\rH^r(C)\otimes_W A$ naturally, and every surjection $A'\surj A$ of discrete $W$-modules induces a surjection $\rH^r(C\LT_W A')\surj \rH^r(C\LT_W A)$.
\end{lemma}
\begin{proof}
The universal-coefficient spectral sequence has only the two columns $\Tor_0^W,\Tor_1^W$ since $W$ is a DVR, giving \eqref{eq:uct} \cite[\href{https://stacks.math.columbia.edu/tag/0H80}{Tag~0H80}]{stacks-project}.
If $\rH^{r+1}(C)$ is free, the last term vanishes and right exactness of tensor product suffices, even if $\rH^r(C)$ has torsion.
\end{proof}

\begin{lemma}\label{lem:marked-linear-lift}
Let $A'\surj A$ in $\Art_W$.
A point $\xi\in F_c(A)$ lifts to $F_c(A')$ if and only if its underlying class in $\rH^r(C\LT_WA)$ lifts to $\rH^r(C\LT_WA')$.
\end{lemma}
\begin{proof}
Necessity follows by forgetting the marking.
Conversely, a class lift gives a period $e'$ over $A'$ and a path $\eta:e'|_A\simeq e$ for a representative $(e,\gamma:e|_k\simeq c)$ of $\xi$.
The path $\gamma\circ(\eta|_k)$ marks $e'$ at $c$, and $\eta$ identifies its image with $\xi$.
\end{proof}

For a complete Noetherian local $W$-algebra $R$ with residue field $k$, write $h_R(A)=\Hom^{\mathrm{cont}}_{W,\mathrm{aug}}(R,A)$.
A hull is a formally smooth natural transformation $h_R\to F_c$ inducing an isomorphism on tangent spaces \cite[\href{https://stacks.math.columbia.edu/tag/06IY}{Tag~06IY}]{stacks-project}.

A bounded finite free representative $P$ of $C$ is \emph{minimal} if $P\otimes_W k$ has zero differential.
One obtains such a model by cancelling contractible summands $[W\xrightarrow{1}W]$ until no differential has a unit entry \cite[\href{https://stacks.math.columbia.edu/tag/0BCC}{Tag~0BCC}, \href{https://stacks.math.columbia.edu/tag/00MT}{Tag~00MT}]{stacks-project}.

\begin{proposition}\label{prop:linear-period-hull}
Choose a minimal bounded finite free representative $P\simeq C$ and Smith bases in which the nonzero entries of $d^r$ are $p^{e_1},\ldots,p^{e_s}$, with $e_j\geq1$.
Then
\[
 \rH^{r+1}(C)_{\tors}\simeq\bigoplus_{j=1}^sW/p^{e_j},
 \qquad
 N:=\operatorname{rank}_WP^r=\dim_k\rH^r(C\LT_Wk).
\]
Transport $c$ to this model and choose a lift $\widetilde c\in P^r$ of its vector in $P^r\otimes_Wk$.
Number the first $s$ coordinates by the nonzero Smith entries.
A hull of $F_c$ is
\begin{equation}\label{eq:linear-hull}
 R_c=W[[x_1,\ldots,x_N]]\big/
 \bigl(p^{e_j}(x_j+\widetilde c_j):1\leq j\leq s\bigr).
\end{equation}
The hull map sends $x\in\mi_A^N$ satisfying these equations to the cycle $\widetilde c+x$ with its constant reduction path to $c$.
\end{proposition}
\begin{proof}
Minimality gives zero differentials on $P\otimes_Wk$, and hence the formula for $N$.
Since the terms of $P$ are free, the identities $d^rd^{r-1}=d^{r+1}d^r=0$ force the rows of $d^{r-1}$ and columns of $d^{r+1}$ corresponding to nonzero Smith entries to vanish.
Thus the blocks $[W\xrightarrow{p^{e_j}}W]$ in degrees $r,r+1$ split off as direct summands of $P$.
In the complement $d^r=0$, so $\rH^{r+1}$ is a submodule of a free module.
This gives the asserted torsion decomposition.

For a discrete $A$, the marked classes have the description
\begin{equation}\label{eq:marked-linear-cycles}
 F_c(A)\simeq
 \frac{\{z\in P^r\otimes_WA:d^rz=0,\ \overline z=c\}}
 {d^{r-1}(P^{r-1}\otimes_W\mi_A)}.
\end{equation}
Indeed, a reduction path is represented in degree $r-1$ over $k$.
Lifting it to $P^{r-1}\otimes_WA$ and changing the cycle by its boundary makes the marking constant.
Since $P\otimes_Wk$ has zero differential, higher homotopies do not change the vector representing this path.
Changes between constant markings therefore have coefficients in $\mi_A$, giving precisely the displayed denominator.
Writing $z=\widetilde c+x$, the cycle equations are $p^{e_j}(x_j+\widetilde c_j)=0$.
Thus $h_{R_c}$ represents the numerator of \eqref{eq:marked-linear-cycles}.

For formal smoothness, let $A'\surj A$, fix such a cycle $z$ over $A$, and prescribe a class in $F_c(A')$ reducing to its image.
Choose a representative $z'$ of this class.
Its reduction differs from $z$ by $d^{r-1}b$ for some $b\in P^{r-1}\otimes_W\mi_A$.
Lift $b$ to $b'\in P^{r-1}\otimes_W\mi_{A'}$.
Then $z'-d^{r-1}b'$ represents the same marked class and lifts $z$ exactly.
On $k[\epsilon]/(\epsilon^2)$ every differential of $P$ vanishes, so the hull map induces the tangent isomorphism $k^N\simeq \rH^r(C\LT_Wk)$.
\end{proof}
Torsion in $\rH^r(C)$ arises from incoming summands $[W\xrightarrow{p^f}W]$ in degrees $r-1,r$.
Each such summand contributes a free hull parameter whose values in $F_c(A)$ are identified modulo $p^f\mi_A$, and these boundary identifications can make the hull map noninjective.

\begin{corollary}\label{prop:target-smooth}
The deformation functor $F_c$ is unobstructed if and only if $\rH^{r+1}(C)$ is torsion-free.
In particular, $\PR^{\cl}$ is unobstructed exactly when $\rH^{r+1}_{\crys}(X/W)$ is torsion-free.
\end{corollary}
\begin{proof}
Sufficiency follows from \cref{lem:uct,lem:marked-linear-lift}.
Conversely, an unobstructed deformation functor has formally smooth hull, a power-series ring over $W$ \cite[\href{https://stacks.math.columbia.edu/tag/0DZK}{Tag~0DZK}]{stacks-project}.
If $s>0$ in \eqref{eq:linear-hull}, then $x_1+\widetilde c_1$ is nonzero modulo $p$ but killed by $p^{e_1}$, a contradiction.
\end{proof}

Thus all actual period obstructions can vanish even when the complete obstruction space $\rH^{r+1}_{\dR}(X/k)$ is nonzero.
The converse in \cref{prop:target-smooth} concerns periods alone.

\subsection{Crystalline comparison and the period map}
\begin{lemma}\label{lem:crystalline-comparison}
For $A\in\PDArt_W^{\an}$ and $Y\in\FX(A)$, there are natural equivalences of unfiltered module objects
\begin{equation}\label{eq:crystalline-chain}
 \RG_{\dR}(Y/A)\simeq
 \RG\bigl(X,\dR^{\pd}_{\cO_X/A}\bigr)
 \simeq \RG_{\crys}(X/W)\LT_W A.
\end{equation}
They are compatible with marked equivalences of deformations, divided-power base change, and Zariski descent.
\end{lemma}
\begin{proof}
Since the induced divided-power algebra of $\cO_Y$ has divided-power reduction $\cO_X$, \cite[Corollary~5.12 and Theorem~5.22]{BT} give the first equivalence.
For the second, form the pushout $A\otimes_W^{\pd}\cO_X$ in sheaves of animated divided-power algebras.
Its divided-power reduction is $\cO_X$ \cite[Proposition~4.11]{BT}.
Filtered base change and unfiltered crystalline invariance \cite[Proposition~5.11 and Theorem~5.22]{BT} therefore identify $\dR^{\pd}_{\cO_X/A}$ with $A\LT_W\dR^{\pd}_{\cO_X/W}$.
Global-sections base change \cite[Lemma~6.12]{BT} and crystalline comparison \cite[Proposition~5.26]{BT} give $\RG_{\crys}(X/W)\LT_W A$.
All these constructions are functorial, which gives the stated compatibilities.
\end{proof}

\begin{remark}\label{rem:not-filtered}
The equivalences \eqref{eq:crystalline-chain} concern only the total complex; its Hodge filtration still varies with $Y$, as emphasized in \cite[Warning~5.23]{BT}.
The period map uses the moving filtered piece $F^r\RG_{\dR}(Y/A)$ and its map to $(\RG_{\crys}(X/W)\LT_W A)$.
\end{remark}

\Needspace{12\baselineskip}
\begin{proposition}\label{prop:period-descent}
Crystalline comparison defines a natural transformation of divided-power formal moduli problems
\begin{equation}\label{eq:nat-period}
 \per_\alpha\colon \FA|_{\pd}\longrightarrow\PR|_{\pd},
\end{equation}
with the following properties:
\begin{enumerate}
\item It sends a marked pair $(Y,\alpha_A)$ over $A\in \PDArt_W^{\an}$ to
\begin{equation}\label{eq:period-map}
 A[-r]\xrightarrow{\alpha_A}F^r\RG_{\dR}(Y/A)
 \longrightarrow\RG_{\crys}(X/W)\LT_W A,
\end{equation}
with its induced reduction path to $c_\alpha$.
\item It commutes with base change and Zariski homotopy descent; on discrete bases, its underlying cohomology class is the crystalline class of $\alpha_A$.

\item For a finite-dimensional $k$-vector space $V$ and $n\geq0$, its restriction to the marked form fibre of the constant deformation over $k\oplus^{\pd}V[n]$ is
\begin{equation}\label{eq:period-form-variation}
 \Omega^\infty\bigl(F^r\RG_{\dR}(X/k)[r]\otimes_k V[n]\bigr)
 \longrightarrow
 \Omega^\infty\bigl(\RG_{\dR}(X/k)[r]\otimes_k V[n]\bigr),
\end{equation}
induced by the Hodge inclusion.
\end{enumerate}
\end{proposition}
\begin{proof}
The comparison \eqref{eq:crystalline-chain} and the filtered inclusion are natural in the marked deformation and commute with Zariski descent.
The marking of $\alpha_A$ thus supplies the reduction path in \eqref{eq:period-map}, and smooth comparison gives the stated crystalline class.
On the constant deformation, translate both fibres by the constant lift.
Then \eqref{eq:filtered-basechange} gives \eqref{eq:period-form-variation}.
\end{proof}
Formula \eqref{eq:period-form-variation} describes only the variation of the form on a constant deformation; \cref{sec:tangent} computes the full derivative, including the contribution from geometric deformations of underlying varieties.

\begin{remark}\label{rem:no-unrestricted-period}
In general, \eqref{eq:nat-period} does not extend to a morphism $\FA\to\PR$ on all animated Artinian bases.
Indeed, take $X=E$ an elliptic curve, $r=1$, and $\alpha$ a nonzero invariant differential.
For a discrete Artinian $k$-algebra $A$, translations of the constant pair by $\widehat E(A)=\ker(E(A)\to E(k))$ would map to the period automorphism group $\pi_1(\PR(A),y_A)\simeq \rH^0_{\dR}(E/k) \otimes_k \mi_A \simeq(\mi_A,+)$, where $y_A$ is its image under the proposed extension.
Naturality would therefore give a homomorphism $f:\widehat E\to\widehat{\mathbf G}_a$ to the additive formal group.
Compatibility on dual numbers with trivial higher divided powers and \cref{thm:tangent} force $df_0$ to be an isomorphism, given up to sign by contraction with $\alpha$.
Thus $f$ is invertible as a power series, whereas
\[
 f\circ[p]_{\widehat E}
 =[p]_{\widehat{\mathbf G}_a}\circ f=0
\]
would force $[p]_{\widehat E}=0$, contradicting finiteness of $[p]\colon E\to E$.

The same argument applies to the symplectic surface $E_1\times E_2$ with the exterior product of nonzero invariant differentials $\alpha_i$.
Translations in the first factor give differential $v\mapsto\pm\alpha_1(v)[\operatorname{pr}_2^*\alpha_2]$.
This class of the second factor is nonzero by K\"unneth and the Hodge inclusion on $E_2$.
Composing with a linear functional nonzero on it gives the same contradiction.
\end{remark}

\section{The derivative of the period map}\label{sec:tangent}
Keep the notation of \cref{sec:forms}.
We compute the derivative of $\per_{\alpha}$ from the tangent extension of the pair and the crystalline comparison homotopy.

\subsection{The tangent extension and the Kaledin--Verbitsky complex}\label{subsec:the tangent extension of the pair}
Work in the stable $\infty$-category $\Mod(X,k)$ of sheaves of $k$-modules on $X$.
Put
\[
 a \colon T_X\longrightarrow F^r\Omega_X^\bullet[r],\qquad
 a(v)=\cL_v\alpha.
\]
Since $\alpha$ is closed, this is a $k$-linear map of complexes, with $T_X$ in degree zero.
With cohomological shifts its cofibre is
\[
 \cofib(a)=
 [T_X\xrightarrow{a}\Omega_X^r\xrightarrow{(-1)^rd}\Omega_X^{r+1}
 \xrightarrow{(-1)^rd}\cdots],
 \qquad T_X\text{ in degree }-1.
\]
As in \cite[\S 6]{KV}, we also use the complex
\[
 \cK_\alpha^\bullet=
 [T_X\xrightarrow{\cL_{(-)}\alpha}\Omega_X^r \xrightarrow{d}\Omega_X^{r+1}\xrightarrow{d}\cdots],
\]
with $T_X$ in degree zero, $\Omega_X^r$ in degree one, and the displayed positive differentials.
We call it the \emph{Kaledin--Verbitsky complex} of the closed form $\alpha$, or KV complex for short.

The differential on $M[s]$ is $(-1)^s d_M$.
Thus the chain isomorphism $I:\cK_\alpha^\bullet[1]\iso\cofib(a)$ is $-1$ on $T_X$ and $(-1)^{(r+1)n}$ on $\Omega_X^{r+n}$ for $n\geq0$.
In particular it fixes $\Omega_X^r$, as required by \eqref{eq:period-form-variation}, and changes the sign of the projection to $T_X[1]$.
\begin{lemma}\label{lem:pair-tangent}
There is a natural cofibre sequence in $\Perf(k)$:
\begin{equation}\label{eq:pair-triangle}
 \begin{gathered}
 \RG(X,F^r\Omega_X^\bullet)[r]\longrightarrow\TT_{\FA}
 \longrightarrow\RG(X,T_X)[1]
 \\
 \xrightarrow{-\cL_{(-)}\alpha}
       \RG(X,F^r\Omega_X^\bullet)[r+1],
 \end{gathered}
\end{equation}
and an identification
\begin{equation}\label{eq:pair-tangent}
 \TT_{\FA}\simeq\RG(X,\cK_\alpha^\bullet)[1].
\end{equation}
\end{lemma}
\begin{proof}
By \cref{prop:pair-fmp} and \eqref{eq:tangent-X}, the fibre and quotient of the tangent extension are $\RG(X,F^r\Omega_X^\bullet)[r]$ and $\RG(X,T_X)[1]$.
To identify the connecting map, trivialize the geometric deformation on smooth affine charts.
Over the dual numbers $k[\epsilon]/(\epsilon^2)$, an infinitesimal automorphism $1+\epsilon v$ changes the constant form by
\[
 (1+\epsilon v)^*\alpha-\alpha=\epsilon\cL_v\alpha.
\]
Thus the infinitesimal action is $a$.
The deformation problem of a local pair is the homotopy quotient of the form fibre by changes of this trivialization.
Linearizing this quotient gives the cofibre of the action map $a$.
Rotating the cofibre sequence of $a$ gives the connecting arrow $-a[1]$ in \eqref{eq:pair-triangle}.

This action calculation is natural in the coefficient module.
For a connective perfect module $V$, choose a simplicial vector space $V_\bullet$ representing it.
On a polynomial chart $P$, filtered base change identifies the relative complex in degree $j$ with $\Omega^\bullet_{P/k}\otimes_k(k\oplus V_j)$.
The universal derivation gives the same coefficient-linear Lie derivative in every simplicial degree.
Realizing these module maps computes the action with coefficients in $V$, including all shifted tests.
Taking the stable descent limit of \cref{sec:descent} proves \eqref{eq:pair-triangle}.
The isomorphism $I$ gives \eqref{eq:pair-tangent}.
\end{proof}

\subsection{The crystalline comparison homotopy}
By \cref{prop:period-descent}, the derivative on the form fibre is induced by the filtered inclusion
\[
 j:F^r\Omega_X^\bullet[r]\longrightarrow\Omega_X^\bullet[r].
\]
For every $M$ in the stable $\infty$-category $\Mod(X,k)$, the universal property of the cofibre gives a pullback square of spaces
\begin{equation}\label{eq:maps-from-cofibre}
\begin{tikzcd}[column sep=large,row sep=large]
 \Map_{\Mod(X,k)}(\cofib(a),M)\ar[r]\ar[d] &
 \Map_{\Mod(X,k)}(F^r\Omega_X^\bullet[r],M)\ar[d,"a^*"]\\
 \{0\}\ar[r] &
 \Map_{\Mod(X,k)}(T_X,M).
\end{tikzcd}
\end{equation}
Here $a^*$ is precomposition with $a$, and the bottom arrow selects the zero morphism.
Extending $j$ to the pair tangent object therefore requires a choice of nullhomotopy of $ja$.
For the period map, this homotopy comes from \cref{lem:crystalline-comparison}.
Cartan's formula gives
\[
 \cL_v\alpha=(d\iota_v+\iota_vd)\alpha =d(\iota_v\alpha).
\]
The following calculation identifies contraction with the homotopy induced by that crystalline--de Rham comparison, including its naturality on shifted divided-power tests.

\begin{lemma}\label{lem:pd-diagonal-homotopy}
Let $A=k\oplus V$, where $V$ is a discrete $k$-vector space endowed with trivial higher divided powers, and put $B= A[x_1,\ldots, x_e]$. Consider the divided-power polynomial ring over $B$:
\[
Q=B\langle t_1,\ldots,t_e\rangle.
\]
The vertex maps $x_i\mapsto x_i$ and $x_i\mapsto x_i+t_i$ induce $p_0,p_1 \colon \Omega_{B/A}^\bullet\rightrightarrows \Omega_{Q/A}^{\bullet,\pd}$.
They admit a homotopy $H$, given by the divided-power Poincar\'e lemma in the variables $t_1,\ldots,t_e$, satisfying
\[
 dH+Hd=p_1-p_0,\qquad cH=0.
\]
Here $c$ sets $t_i=dt_i=0$.
For every $A$-derivation $\delta:B\to VB$, evaluation at $t_i=\delta(x_i)$ sends $H$ to the contraction $\iota_\delta$, a homotopy from the identity to $(1+\delta)^*$.
\end{lemma}
\begin{proof}
Write $R=A\langle t_1,\ldots,t_e\rangle$ and put
\[
 C_i=[A\langle t_i\rangle\xrightarrow{d_i}
                  A\langle t_i\rangle\,dt_i],\qquad
 C=C_1\otimes_A\cdots\otimes_A C_e
   =\Omega_{R/A}^{\bullet,\pd},
\]
with $C_i$ in degrees zero and one.
Since $Q=B\otimes_A R$, the decomposition of differentials into the $dx_i$ and $dt_i$ gives an identification of complexes
\[
 \Omega_{Q/A}^{\bullet,\pd}
 =\Omega_{B/A}^\bullet\otimes_A C.
\]
Here the differential on a tensor $\omega\otimes\eta$, with $\deg(\omega)=a$, is $d_B\omega\otimes\eta+(-1)^a\omega\otimes d_C\eta$.
Thus the divided-power Poincar\'e lemma \cite[\href{https://stacks.math.columbia.edu/tag/07LC}{Tag~07LC}]{stacks-project} applies in the $t$-direction with coefficient ring $A$ and coefficient module $\Omega_{B/A}^a$ in each $x$-degree $a$.
We now make its contraction and the signs of the total differential explicit.

Let $\varepsilon_i:C_i\to A$ set $t_i=dt_i=0$, let $u_i:A\to C_i$ include the constants, and put $E_i=u_i\varepsilon_i$.
The identity $d_i\gamma_m(t_i)=\gamma_{m-1}(t_i)\,dt_i$ for $m\geq1$ shows that the $A$-linear degree-minus-one map
\[
 h_i\bigl(\gamma_m(t_i)\,dt_i\bigr)=\gamma_{m+1}(t_i),\qquad
 h_i\bigl(\gamma_m(t_i)\bigr)=0
\]
satisfies $d_ih_i+h_id_i=1-E_i$ and $\varepsilon_ih_i=0$.
On $C$ use the tensor homotopy
\[
 h_t=\sum_{i=1}^e
 E_1\otimes\cdots\otimes E_{i-1}\otimes h_i
       \otimes 1^{\otimes(e-i)},
\]
with the Koszul sign convention for tensor products of graded maps.
The identities for the $h_i$ telescope to $d_Ch_t+h_td_C=1-E_1\otimes\cdots\otimes E_e$.
Moreover, $(\varepsilon_1\otimes\cdots\otimes\varepsilon_e)h_t=0$.
Extend this to the total complex by
\[
 h(\omega\otimes\eta)=(-1)^a\omega\otimes h_t(\eta),
 \qquad \omega\in\Omega_{B/A}^a.
\]
This sign cancels the two terms involving $d_B\omega$ in $dh+hd$.
Since $p_0$ includes the constants in $C$ and $c$ augments $C$, we obtain $dh+hd=1-p_0c$ and $ch=0$.
Finally $cp_1=1$, so $H=hp_1$ satisfies $dH+Hd=p_1-p_0$ and $cH=0$.

Put $J=VB$ and $g=1+\delta$, and equip $Q$ with the PD ideal $J_Q$ generated by $J$ and the $t_i$.
Evaluation $t_i\mapsto\delta(x_i)$, $dt_i\mapsto d\delta(x_i)$ is a map of PD de Rham complexes: it is induced by a PD map $(Q,J_Q)\to(B,J)$, since the higher divided powers on $J$ vanish.
Give $\Omega_{B/A}^\bullet$ weight zero and assign weights $1,1,m$ to $t_i,dt_i,\gamma_m(t_i)$, respectively.
Both $d_C$ and $h_t$ preserve weight.
After evaluation, every term of weight at least two vanishes: $J^2=0$, the coefficients of $d\delta(x_i)$ lie in $J$, and $\gamma_m(\delta(x_i))=0$ for $m>1$.
The weight-zero part is killed by $h$, as are the weight-one terms containing a $t_i$ but no $dt_i$.
For a weight-one term containing $dt_i$ in the $j$th differential position, moving it past the $a-j$ remaining differentials and applying $h$ gives the sign $(-1)^{a-j}(-1)^{a-1}=(-1)^{j-1}$ and replaces $dt_i$ by $t_i$.
Evaluation then gives $\sum_i\partial f_j/\partial x_i\,\delta(x_i)=\delta(f_j)$.
Thus the evaluated homotopy is contraction:
\begin{equation}\label{eq:polynomial-contraction}
 H_\delta(f_0\,df_1\wedge\cdots\wedge df_a)
 =\sum_{j=1}^a(-1)^{j-1}f_0\delta(f_j)
 \,df_1\wedge\cdots\widehat{df_j}\cdots\wedge df_a.
\end{equation}
Evaluation sends $p_1$ to $g^*$ and $p_0$ to the identity, so
\begin{equation}\label{eq:cartan-identity}
 g^*-1=dH_\delta+H_\delta d=\cL_\delta,
 \qquad H_\delta=\iota_\delta.
\end{equation}
\end{proof}

Locally on $X$, let $A=k\oplus^{\pd}V$ for a finite-dimensional $k$-vector space $V$, and write $\alpha_A$ for the constant lift of $\alpha$.
For an automorphism $g$ of the constant deformation over $A$ reducing to the identity, the reduction-compatible naturality of \eqref{eq:crystalline-chain} gives a path from the identity to $g^*$ on the total de Rham complex.
Evaluating this path at $\alpha_A$ and translating by $-\alpha_A$ gives a path from $0$ to $(g^*-1)\alpha_A$.
Linearizing these paths in such automorphisms gives a path
\[
 0\Longrightarrow ja\quad\text{in}\quad
 \Map_{\Mod(X,k)}(T_X,\Omega_X^\bullet[r]).
\]
The following proposition identifies this homotopy with contraction.

\begin{proposition}\label{lem:pd-cartan}
The nullhomotopy of $ja \colon T_X\to\Omega_X^\bullet[r]$ in $\Mod(X,k)$ constructed above is given, before shifting, by contraction
\begin{equation}\label{eq:cartan-contraction}
 \iota_\alpha \colon T_X\longrightarrow\Omega_X^{r-1}, \qquad v\longmapsto\iota_v\alpha,
\end{equation}
with $d(\iota_v\alpha)=\cL_v\alpha$.
In the shifted target, this nullhomotopy is represented by the graded map $h \colon T_X\to\Omega_X^\bullet[r]$ of degree $-1$, given by
\[
 h(v)=(-1)^r\iota_v\alpha,\qquad (-1)^r d\,h=ja.
\]
Here the sign comes from the differential $(-1)^r d$ on $\Omega_X^\bullet[r]$.
This identification is compatible with restriction and natural on $k\oplus^{\pd}V$ for every connective perfect $k$-module $V$.
\end{proposition}
\begin{proof}
Work first on a polynomial chart, with $A,B,Q,J,J_Q$ as in \cref{lem:pd-diagonal-homotopy}.
Filtered base change and the induced divided-power comparison \cite[Proposition~5.11 and Corollary~5.12]{BT} identify the polynomial and PD-polynomial complexes in that lemma with
\[
 M_B=\dR^{\pd}_{B/A},\qquad M_Q=\dR^{\pd}_{Q/A}.
\]
Put $P=B/J=Q/J_Q=k[x_1,\ldots,x_e]$ and $M_P=\dR^{\pd}_{P/A}$.
The natural unfiltered equivalences of \cite[Theorem~5.22]{BT} give
\[
 q_B:M_B\iso M_P,\qquad q_Q:M_Q\iso M_P,
\]
with $q_Qp_0=q_Qp_1=q_B$ and $q_Bc=q_Q$, including their natural coherences.
These are the reduction equivalences used in \cref{lem:crystalline-comparison}; \cite[Proposition~5.26]{BT} identifies their globalization with Berthelot's crystalline cohomology.
The classical computation by PD diagonal envelopes is given in \cite[\href{https://stacks.math.columbia.edu/tag/07LG}{Tag~07LG} and \href{https://stacks.math.columbia.edu/tag/07LH}{Tag~07LH}]{stacks-project}.

Here $c:M_Q\to M_B$ is an equivalence, either by the explicit contraction of \cref{lem:pd-diagonal-homotopy} or by the displayed reduction equivalences.
Consequently
\[
 c_*:\Map_{\Mod_A}(M_B,M_Q)\iso
                         \Map_{\Mod_A}(M_B,M_B)
\]
has contractible homotopy fibre over $1_{M_B}$.
The vertices $p_0,p_1$ belong to this fibre with their constant augmentation paths, and $cH=0$ says that $H$ is a path between them in this fibre.
Postcomposition with $q_B$ identifies it with the contractible fibre
\[
 \fib_{q_B}\left(
 \Map_{\Mod_A}(M_B,M_Q)\xrightarrow{(q_Q)_*}
 \Map_{\Mod_A}(M_B,M_P)\right).
\]
The comparison path is the path in this latter fibre obtained from the natural reduction maps: both vertices reduce to $1_P$, and their paths to $q_B$ are those supplied by the same augmentation diagram.
Thus its specified augmentation normalization agrees with that of $H$, and contractibility identifies the two paths together with their coherences.
For an $A$-derivation $\delta:B\to J$, put $g=1+\delta$ and let $e_\delta:Q\to B$ fix $B$ and send $t_i$ to $\delta(x_i)$.
It satisfies $q_Be_\delta=q_Q$ with these same reduction coherences.
It therefore takes this identification to the comparison path from $1$ to $(1+\delta)^*$ on $M_B$, whose homotopy is $\iota_\delta$ by \eqref{eq:polynomial-contraction}.
Here the substitution $t_i\mapsto\delta(x_i)$ and $dt_i\mapsto d\delta(x_i)$ composes the universal homotopy $H$ with the map of de Rham complexes defined by $e_\delta$, giving $H_\delta$.
For a closed $r$-form $\beta$ on $\Spec P$, let $\beta_A$ be its pullback to $\Spec B$.
Applying this comparison homotopy to $\beta_A$ means precomposing its path with $\beta_A:A[-r]\to M_B$.
Its chain representative is $H_\delta(\beta_A)=\iota_\delta\beta_A$; closedness gives $d(H_\delta(\beta_A))=(g^*-1)(\beta_A)$.

This uniqueness also holds for parameter diagrams.
Fix the polynomial algebra $P$, and let $I$ index a diagram of discrete coefficient spaces $V$ and derivations $\delta:P\to P\otimes_kV$, with coefficient maps carrying each derivation to the next.
All the preceding arrows, their reductions, and their evaluations form diagrams of $k$-modules, and the formula for $H$ is natural in these coefficient maps.
Since $c$ and $q_B$ are objectwise equivalences, they are equivalences in $\Fun(I,\Mod_k)$.
The same mapping-fibre argument in this $\infty$-category, with the diagram $M_B$ as source, identifies $H$ with the comparison path as a path of natural transformations.
In particular, it supplies all compatibilities in the coefficient and derivation parameters.

For a connective perfect $k$-module $V$, choose a simplicial vector space $V_\bullet$ representing it, with each $V_j$ finite-dimensional.
The full derived derivation space on $P$ is
\[
 \Map_{\Mod_P}(\Omega^1_{P/k},P\otimes_kV).
\]
Since $\Omega^1_{P/k}$ is finite free, this space is computed by the simplicial spaces of degreewise derivations into $P\otimes_kV_j$.
Apply the preceding argument to these parameter diagrams, with $A_j=\operatorname{sqz}^{\pd}_k(V_j)$, $B_j=A_j[x_1,\ldots,x_e]$, and $Q_j=B_j\langle t_1,\ldots,t_e\rangle$.
The functors $\operatorname{sqz}^{\pd}_k$ and $\dR^{\pd}$ preserve geometric realizations \cite[Definition~4.32, Corollary~4.7, and Definition~5.6]{BT}.
Realizing the diagrams of divided-power arrows and their comparison maps therefore gives the corresponding diagram over $A=\operatorname{sqz}^{\pd}_k(V)$, together with its augmentation normalization.
In every simplicial degree,
\[
 \Omega^\bullet_{(k\oplus V_j)[x]/(k\oplus V_j)}
 =\Omega^\bullet_{k[x]/k}\otimes_k(k\oplus V_j).
\]
The evaluated homotopy $\iota_\delta$ is linear in the coefficients $V_j$, so its realization is contraction with coefficients in $V$.
The diagramwise identification above makes it the comparison homotopy for every such $V$, including every shifted test.

Finally, cover $X$ by smooth affine opens admitting \'etale coordinates.
The evaluated contraction is intrinsic and commutes with localization and \'etale pullback, so these formulas agree on coordinate refinements.
Since the crystalline comparison and its normalized identification are natural on the same refinements, they define the same morphism of sheaf tangent complexes, which descends to $X$ by \cref{sec:descent}.
Evaluation at the closed form $\alpha$ gives $\cL_v\alpha=d(\iota_v\alpha)$ and \eqref{eq:cartan-contraction}.
\end{proof}

\subsection{The tangent morphism}
Combining the Hodge inclusion with \cref{lem:pd-cartan} gives the full derivative.

\begin{theorem}\label{thm:tangent}
The tangent morphism of $\per_\alpha:\FA|_{\pd}\to\PR|_{\pd}$ has the following descriptions.
\begin{enumerate}
\item Under \eqref{eq:pair-tangent} and \eqref{eq:tangent-period}, it is $\RG(X,f_\alpha)[1]$, where
\begin{equation}\label{eq:K-to-DR}
 f_\alpha:\cK_\alpha^\bullet\longrightarrow\Omega_X^\bullet[r-1]
\end{equation}
is defined in nonnegative cohomological degrees as
\[
\begin{tikzcd}[column sep=large,row sep=large]
 T_X\ar[r,"\cL_{(-)}\alpha"]\ar[d,"(-1)^{r-1}\iota_\alpha"'] &
 \Omega_X^r\ar[r,"d"]\ar[d,equal] &
 \Omega_X^{r+1}\ar[r,"d"]\ar[d,"(-1)^{r-1}\mathrm{id}"] &
 \cdots\\
 \Omega_X^{r-1}\ar[r,"(-1)^{r-1}d"] &
 \Omega_X^r\ar[r,"(-1)^{r-1}d"] &
 \Omega_X^{r+1}\ar[r,"(-1)^{r-1}d"] &
 \cdots
\end{tikzcd}
\]
Here $d$ is the ordinary differential on the de Rham complex, and the columns are indexed by cohomological degree.
The vertical map in degree $q\geq1$ is $(-1)^{(r-1)(q-1)}\mathrm{id}$; all components in negative degrees are zero.

\item For any $\alpha$ the tangent morphism factors through $\RG(X,F^{r-1}\Omega_X^\bullet)[r]$.
If $\iota_\alpha$ is an isomorphism, the factorization identifies it with the inclusion
\begin{equation}\label{eq:tangent-main}
 \TT_{\FA}\simeq\RG(X,F^{r-1}\Omega_X^\bullet)[r]
 \xrightarrow{\ j\ }\RG(X,\Omega_X^\bullet)[r]
 \simeq\TT_{\PR}.
\end{equation}
\end{enumerate}
\end{theorem}
\begin{proof}
By \cref{lem:pair-tangent}, the source tangent object is $\RG(X,\cofib(a))$.
The derivative restricts to $j$ on the form fibre by \eqref{eq:period-form-variation}, and \cref{lem:pd-cartan} identifies its comparison nullhomotopy with $h$.
The cofibre property \eqref{eq:maps-from-cofibre} therefore gives a chain map
\[
 \Phi:\cofib(a)\longrightarrow\Omega_X^\bullet[r]
\]
with component $h=(-1)^r\iota_\alpha:T_X\to\Omega_X^{r-1}$ in degree $-1$ and the identity on $\Omega_X^{r+n}$ in every degree $n\geq0$.
Transporting along $I$ and shifting by $-1$ gives $f_\alpha=(\Phi\circ I)[-1]$, with the vertical maps shown in the diagram.
Naturality in connective perfect coefficients and descent, proved in \cref{lem:pd-cartan}, identify $\RG(X,\Phi)$ with the tangent morphism of the period map on every shifted divided-power test.

The components of $\Phi$ land in $F^{r-1}\Omega_X^\bullet[r]$ and give a morphism of fibre sequences
\[
\begin{tikzcd}[column sep=large]
 F^r\Omega_X^\bullet[r]\ar[r]\ar[d,equal]&
 \cofib(a)\ar[r]\ar[d,"\psi_\alpha"]&
 T_X[1]\ar[d,"{(-1)^r\iota_\alpha[1]}"]\\
 F^r\Omega_X^\bullet[r]\ar[r]& F^{r-1}\Omega_X^\bullet[r]\ar[r]&
 \Omega_X^{r-1}[1].
\end{tikzcd}
\]
The right square is Cartesian since the left map is the identity.
Under \eqref{eq:nondeg}, $\psi_\alpha$ is a chain isomorphism.
Taking derived global sections gives \eqref{eq:tangent-main}.
On $k\oplus^{\pd}V[n]$ this amounts to tensoring the inclusion with $V[n]$ and applying $\Omega^\infty$ by \eqref{eq:tangent-convention}.
\end{proof}

\subsection{Tangent and obstruction spaces}
\begin{corollary}\label{cor:period-obstruction-map}
The period map $\per_\alpha:\FA|_{\pd}\to\PR|_{\pd}$ induces the maps
\[
 \begin{aligned}
 \HH^1(X,\cK_\alpha^\bullet)&\longrightarrow \rH^r_{\dR}(X/k)
       &&\text{on tangent spaces},\\
 \HH^2(X,\cK_\alpha^\bullet)&\longrightarrow \rH^{r+1}_{\dR}(X/k)
       &&\text{on complete obstruction spaces}.
 \end{aligned}
\]
Both are induced by $f_\alpha$.
Under \eqref{eq:nondeg}, the maps in degrees $i=-1,0,1$ are
\[
 \rH^i(\TT_{\FA})\simeq\HH^{r+i}(X,F^{r-1}\Omega_X^\bullet)
 \longrightarrow\rH^{r+i}_{\dR}(X/k)
\]
induced by the filtered inclusion.
\end{corollary}
\begin{proof}
Take cohomology in \cref{thm:tangent}, using that restriction to divided-power bases preserves the tangent objects.
\end{proof}
\section{Proof of the main criterion}\label{sec:main-proof}
The proof of \cref{thm:main-tuple} combines injectivity on complete obstruction spaces, unobstructedness of periods, and Brantner--Taelman bootstrapping.
At $p=2$, this requires the initial tuple lift constructed in \cref{sec:char-two}.

\subsection{Naturality of complete obstructions}\label{sec:ob-naturality}
Let $A'\surj A$ be a divided-power elementary extension with kernel $I$, and let $x=(Y,\alpha_A)\in\FA(A)$.
By \cref{sec:formal}, both restrictions in \eqref{eq:nat-period} send its classifying square to homotopy pullbacks, and naturality gives a homotopy-commutative diagram
\begin{equation}\label{eq:ob-square}
\begin{tikzcd}[column sep=large,row sep=large]
 \FA(A)\ar[r,"\per_\alpha"]\ar[d,"\ob"]&
 \PR(A)\ar[d,"\ob"]\\
 \FA(k\oplus^{\pd}I[1])\ar[r]&
 \PR(k\oplus^{\pd}I[1]).
\end{tikzcd}
\end{equation}
Its lower map is the derivative on the shifted square-zero test with coefficient module $I[1]$.
On connected components, it is the complete obstruction map of \cref{cor:period-obstruction-map} tensored with $I$.

On the target, the coefficient extension supplies the distinguished triangle
\begin{equation}\label{eq:crystal-triangle}
 \begin{gathered}
 \RG_{\dR}(X/k)\otimes_k I
 \longrightarrow\RG_{\crys}(X/W)\LT_W A'\\
 \longrightarrow\RG_{\crys}(X/W)\LT_W A\xrightarrow{+1}.
 \end{gathered}
\end{equation}
Tensoring the classifying square with $\RG_{\crys}(X/W)$ gives the same fibre sequence.
After shifting by $r$ and applying $\Omega^\infty$, the classifying map therefore evaluates the connecting morphism on the period.
The reduction path supplies its marking at $c_\alpha$.
Write $\partial_{A'/A}$ for the boundary in degree $r$.
This coefficient boundary is defined for any elementary extension, even when the period map is unavailable.

\begin{proposition}\label{prop:ob-comparison}
Under \eqref{eq:nondeg}, the complete pair obstruction satisfies
\begin{equation}\label{eq:ob-identity}
 j\bigl(\ob_{\FA}(x;A'/A)\bigr)
       =\partial_{A'/A}[\alpha_A]_{\crys}
       \quad\text{in }\rH^{r+1}_{\dR}(X/k)\otimes_k I.
\end{equation}
Here $[\alpha_A]_{\crys}\in\rH^r\bigl(\RG_{\crys}(X/W)\LT_W A\bigr)$ is the underlying crystalline period class, and the pair obstruction belongs to $\HH^{r+1}(X,F^{r-1}\Omega_X^\bullet)\otimes_k I$.
\end{proposition}
\begin{proof}
Take connected components of \eqref{eq:ob-square}, use \cref{cor:period-obstruction-map} for the lower map, and use \eqref{eq:crystal-triangle} for the target obstruction.
Completeness of the source obstruction follows from its lift-space description \eqref{eq:lift-space}, since $\FA$ is a formal moduli problem.
\end{proof}

The lift-space construction makes \eqref{eq:ob-identity} compatible with automorphisms and changes of representative.
Under \eqref{eq:nondeg}, classical \v Cech--de Rham descent gives an obstruction in the same group. We do not need to identify the two classes.
\subsection{Degreewise Hodge conditions}\label{sec:hodge}
The following lemma translates the numerical equality $(\HD_n)$ into the filtered injectivity and surjectivity used below.

\begin{lemma}\label{lem:local-strictness}
Let $(D,F)$ be a bounded complex over a field with a finite filtration and finite-dimensional cohomology in every graded piece.
Suppose
\[
 \dim \rH^n(D)=\sum_a\dim \rH^n(\gr_F^aD).
\]
For every $a$, the maps $\rH^n(F^aD)\to \rH^n(D)$ are injective, and both
\[
 \rH^n(F^aD)\longrightarrow \rH^n(\gr_F^aD),\qquad
 \rH^{n-1}(F^aD)\longrightarrow \rH^{n-1}(\gr_F^aD)
\]
are surjective.
\end{lemma}
\begin{proof}
Let $\delta_a^i:\rH^i(\gr_F^a D)\to\rH^{i+1}(F^{a+1}D)$ be the connecting maps.
Summing the dimension identities from the long exact sequences of the filtration gives
\[
 \sum_a\dim\rH^n(\gr_F^aD)-\dim\rH^n(D)
 =\sum_a\bigl(\operatorname{rank}\delta_a^{n-1}+
              \operatorname{rank}\delta_a^n\bigr).
\]
By hypothesis every term on the right vanishes.
The same sequences give both surjections and the injections $\rH^n(F^{a+1}D)\into\rH^n(F^aD)$, whose composites give the result.
\end{proof}

\subsection{The initial lift in characteristic two}\label{sec:char-two}
We separate the lifting of a form on a prescribed $W_2$-lift from the existence of the geometric lift.
Both arguments work for every $p$.

\begin{lemma}\label{lem:fixed-w2-form-lift}
Let $Y/W_2(k)$ be a smooth proper lift of $X$ and assume $(\HD_{r+1})$.
Every $\alpha\in\rH^0(X,\Omega_X^r)$ is closed. It admits a closed relative lift to $Y$ if and only if its de Rham class has vanishing coefficient Bockstein
\[
 \beta[\alpha]=0\quad\text{in }\rH^{r+1}_{\dR}(X/k)
\]
for the crystalline complex and $W_2(k)\surj k$.
In particular, every such form lifts if $\rH^{r+1}_{\crys}(X/W)$ is torsion-free.
\end{lemma}
\begin{proof}
Put $D_2=\RG(Y,\Omega^\bullet_{Y/W_2})$ and $D_1=\RG(X,\Omega_X^\bullet)$.
The Hodge differential $d_1^{r,0}$ enters total degree $r+1$, so $(\HD_{r+1})$ forces it to vanish.
Thus $\alpha$ is closed and lies in $\rH^r(F^rD_1)$.
Tensor $0\to k\xrightarrow{p}W_2\to k\to0$ over $W_2$ with $F^rD_2\to D_2$.
Filtered base change \eqref{eq:filtered-basechange} gives a commutative square
\[
\begin{tikzcd}
 \rH^r(F^rD_1)\ar[r,"\beta_F"]\ar[d]&
 \rH^{r+1}(F^rD_1)\ar[d,"j"]\\
 \rH^r(D_1)\ar[r,"\beta"]&\rH^{r+1}(D_1).
\end{tikzcd}
\]
Crystalline comparison identifies the \emph{unfiltered} complexes $D_i$ with $\RG_{\crys}(X/W)\LT_W W_i(k)$ compatibly with reduction \cite[\href{https://stacks.math.columbia.edu/tag/07MW}{Tag~07MW}, \href{https://stacks.math.columbia.edu/tag/07MU}{Tag~07MU}]{stacks-project}.
The top row uses the filtration of the chosen $Y$.
Since $j$ is injective by \cref{lem:local-strictness}, $\beta_F(\alpha)=0$ exactly when $\beta[\alpha]=0$.
Exactness and \cref{lem:classical-closed-forms} identify the former condition with a closed relative lift.
The last assertion follows from \cref{lem:uct}.
\end{proof}

\begin{proposition}\label{prop:joint-w2}
Suppose \eqref{eq:joint-H2-contraction} is injective and $(\HD_{r_j+1})$ holds for every $j$.
Then $X$ admits a smooth proper lift to $W_2(k)$.
\end{proposition}
\begin{proof}
Put $X'=X\times_{k,F_k}k$ and write $\alpha_j'$ for the base change of $\alpha_j$.
The conjugate spectral sequence is
\[
 E_2^{a,b}=\rH^a(X',\Omega_{X'}^b)
 \Longrightarrow \rH^{a+b}_{\dR}(X/k).
\]
Since $k$ is perfect, the sum of the dimensions of the terms of the conjugate spectral sequence in total degree $r_j+1$ equals the corresponding Hodge dimension sum, which by $(\HD_{r_j+1})$ already equals the dimension of the abutment.
Passing to the next page decreases a total-degree dimension sum by the ranks of the incoming and outgoing differentials.
Consequently, all differentials touching this diagonal vanish; in particular, $d_2^{0,r_j}=0$.

Let $o=\ob(X'/W_2(k))\in \rH^2(X',T_{X'})$.
By \cite[Theorem~1.3 and Corollary~4.4]{AS},
\[
 0=d_2^{0,r_j}(\alpha'_j)
   =-\rH^2(\iota_{\alpha'_j})(o).
\]
To identify the operation, note that \cite[\S2.2 and Corollary~4.3]{AS} describe the underlying extension-class map as exterior comultiplication followed by $1\otimes(-o)$, whose evaluation on a decomposable form is the usual alternating sum of contractions.
No factor $r_j$ or $r_j!$ appears, so the identity also holds at $p=2$.

Flat base change by the field automorphism $F_k$ preserves the injectivity of \eqref{eq:joint-H2-contraction}.
Hence $o=0$, and the complete obstruction theory of smooth schemes gives a $W_2(k)$-lift of $X'$.
Base change by the inverse Witt Frobenius automorphism of $W_2(k)$ yields a lift of $X$, which is smooth and proper because these properties persist across the nilpotent thickening.
\end{proof}

Under the hypotheses of \cref{thm:main-tuple}, apply \cref{lem:fixed-w2-form-lift} to all the $\alpha_j$ on the \emph{same} lift given by \cref{prop:joint-w2}.
This supplies the initial tuple required by \cref{thm:BT} when $p=2$.
Here $W_2(k)\to k$ is not divided-power elementary, but smooth-lift comparison only requires $p$ nilpotent in the base, without a nilpotence condition on the divided powers \cite[\href{https://stacks.math.columbia.edu/tag/07MW}{Tag~07MW}]{stacks-project}.
\subsection{Joint detection of obstructions}\label{sec:proof-main}

\begin{proof}[Proof of \cref{thm:main-tuple}]
The equality $(\HD_{r_j+1})$ kills $d_1^{r_j,0}$, so all the $\alpha_j$ are closed.
The tuple problem is the finite homotopy fibre product of the pair problems over $\FX$.
By \cref{lem:tangent-limits,prop:pair-fmp}, it is a formal moduli problem with perfect tangent object $\TT_{\balpha}$.
Put $E=\RG(X,T_X)[1]$ and
\[
 G=\bigoplus_j\RG(X,F^{r_j-1}\Omega_X^\bullet)[r_j],
 \qquad Q=\bigoplus_j\RG(X,\Omega_X^{r_j-1})[1].
\]
Taking derived global sections of the Cartesian squares in the proof of \cref{thm:tangent} identifies the tangent object of each pair with $E\times_{Q_j}G_j$, where $G_j,Q_j$ are the respective summands.
Their fibre product over $E$ therefore gives the Cartesian square
\[
\begin{tikzcd}[column sep=huge]
 \TT_{\balpha}\ar[r]\ar[d]&G\ar[d]\\
 E\ar[r,"{(({-1})^{r_j}\iota_{\alpha_j}[1])_j}"']&Q.
\end{tikzcd}
\]
The composite of the upper map with the filtered inclusions is the derivative of the product period map.

By \cref{lem:local-strictness} in each degree $r_j+1$, $\rH^0(G)\to\rH^0(Q)$ is surjective.
The long exact sequence for $\TT_{\balpha}\to E\oplus G\to Q$ therefore gives both the surjection $\rH^0(\TT_{\balpha})\surj\rH^0(E)$ and the exact sequence
\[
 0\longrightarrow\rH^1(\TT_{\balpha})
 \longrightarrow\rH^1(E)\oplus\rH^1(G)
 \longrightarrow\rH^1(Q).
\]
The map $\rH^1(E)\to\rH^1(Q)$ is \eqref{eq:joint-H2-contraction} up to the indicated signs, hence injective.
An element mapping to zero in $\rH^1(G)$ must therefore map to zero in $\rH^1(E)$ as well.
Hence $\rH^1(\TT_{\balpha})\to\rH^1(G)$ is injective.
By \cref{lem:local-strictness} again, $\rH^1(G)$ injects into $\bigoplus_j\rH^{r_j+1}_{\dR}(X/k)$.
This proves injectivity on complete obstruction spaces.

The product of the period functors is classically unobstructed by \cref{prop:target-smooth}.
Naturality as in \eqref{eq:ob-square} and completeness now give lifts of the tuple across divided-power elementary extensions.
For $p=2$, \cref{sec:char-two} supplies the initial tuple over $W_2(k)$.
Thus \cref{thm:BT} gives unobstructedness over any infinite $k$.

For finite $k$, extend scalars to $\kk$ and $W(\kk)$.
Proper base change and flatness preserve all the hypotheses, and when $p=2$ the same construction supplies the initial point over $W_2(\kk)$; hence the result holds over the infinite field $\kk$.
For an elementary extension over $k$ with kernel $I$, the complete obstruction lies in $\rH^1(\TT_{\balpha})\otimes_k I$, its formation commutes with scalar extension, and its image over $\kk$ vanishes.
Since extension of scalars is injective on this finite-dimensional vector space, the original obstruction vanishes, and factorization into elementary extensions gives unobstructedness over $k$.

Finally, the tangent surjection $\rH^0(\TT_{\balpha})\surj\rH^0(E)$ proved above gives relative formal smoothness and unobstructedness of $X$ by \cref{lem:hull}.
\end{proof}

\section{Volume forms, symplectic forms, and examples}\label{sec:applications}
This section and the next use \cref{sec:formal,sec:forms,sec:tangent,sec:main-proof} only through \cref{thm:main-tuple}.

\subsection{Varieties with trivial canonical bundle}
\begin{lemma}\label{lem:duality}
Integral crystalline Poincar\'e duality for $X$ gives perfect torsion pairings (with Frobenius twists omitted):
\begin{equation}\label{eq:torsion-duality}
 \rH^i_{\crys}(X/W)_{\tors}\times
 \rH^{2d+1-i}_{\crys}(X/W)_{\tors}\longrightarrow K/W.
\end{equation}
In particular, $\rH^d_{\crys}(X/W)$ is torsion-free if and only if $\rH^{d+1}_{\crys}(X/W)$ is torsion-free.
\end{lemma}
\begin{proof}
Put $C=\RG_{\crys}(X/W)$.
The compatible finite-level trace pairings of \cite[VII, \S2.1]{Berthelot} give $C\simeq\RHom_W(C,W)[-2d]$ by perfectness.
Since $W$ has global dimension one, we have
\[
 \begin{aligned}
 0\longrightarrow{}&\Ext_W^1(\rH^{2d+1-i}_{\crys}(X/W),W)
 \longrightarrow \rH^i_{\crys}(X/W)\\
 &\longrightarrow\Hom_W(\rH^{2d-i}_{\crys}(X/W),W)\longrightarrow0.
 \end{aligned}
\]
The last term is free, and for a finite torsion module $T$, $\Ext_W^1(T,W)=\Hom_W(T,K/W)$.
Thus the torsion in degree $i$ is dual to that in degree $2d+1-i$.
\end{proof}

\begin{proof}[Proof of \cref{thm:main-volume}]
Contraction with the chosen volume form $\eta$ identifies $T_X$ with $\Omega_X^{d-1}$, so it is injective on $\rH^2$.
By \cref{lem:duality}, torsion-freeness of $\rH^d_{\crys}(X/W)$ implies torsion-freeness of $\rH^{d+1}_{\crys}(X/W)$.
Apply \cref{thm:main-tuple} with $r=d$.
Top-degree forms are closed, and a lift of $\eta$ remains nowhere vanishing by Nakayama's lemma.
\end{proof}

\subsection{Symplectic varieties}\label{subsec:symplectic vareties}
\begin{lemma}\label{lem:pfaffian}
If $\iota_\sigma:T_X\to\Omega_X^1$ is an isomorphism for a two-form $\sigma$, then $d=2n$ and $\omega_X\simeq\cO_X$.
\end{lemma}
\begin{proof}
The corresponding nondegenerate alternating pairing has even rank and admits local symplectic bases.
Changes between these bases have determinant one; equivalently, the integral Pfaffian polynomial transforms as a top exterior form.
The resulting nowhere-vanishing section $\Pf(\sigma)$ trivializes $\omega_X$.
This argument also works at $p=2$ and when $p$ divides $n!$, since the relation $\sigma^{\wedge n}=n!\,\Pf(\sigma)$ is not used to define $\Pf(\sigma)$.
\end{proof}

\begin{proof}[Proof of \cref{thm:main-symplectic}]
The differential $d_1^{2,0}$ enters total degree three, so $(\HD_3)$ makes $\sigma$ closed.
Apply \cref{thm:main-tuple} with $r=2$, using the contraction isomorphism.
Nondegeneracy persists by Nakayama's lemma.
\end{proof}

\begin{remark}\label{rem:contraction-rank}
An isomorphism \eqref{eq:nondeg} forces $d=\binom d{r-1}$, hence $r=d$ or $r=2$.
These give a volume form (using $\Omega_X^{d-1}\simeq T_X\otimes\omega_X$) or a symplectic form, respectively, and coincide for $d=2$.
In either case $\omega_X$ is trivial by definition or \cref{lem:pfaffian}.
Joint injectivity on $\rH^2$ imposes no such rank restriction (\cref{sec:examples}).
\end{remark}

\begin{example}\label{ex:abelian}
Let $A/k$ be an abelian variety of dimension $g$.
A basis $\alpha_1,\ldots,\alpha_g$ of invariant one-forms identifies $T_A$ with $\cO_A^{\oplus g}$ by joint contraction.
The Hodge--de Rham spectral sequence degenerates \cite[Proposition~5.1]{Oda}, and crystalline cohomology is the exterior algebra on the free module $\rH^1_{\crys}(A/W)$ \cite[II, \S7.1]{IllusieDRW}.
Thus \cref{thm:main-tuple} applies in every characteristic.
It recovers unobstructedness of the unpolarized deformation functor, whose tangent space has dimension $g^2$, and also gives relative lifting of the chosen invariant basis.
With these one-forms, the criterion uses crystalline degree two in every characteristic, independently of $g$.
\end{example}

\begin{example}\label{ex:k3}
For a K3 surface $S/k$, crystalline cohomology is free, the Hodge--de Rham spectral sequence degenerates, and $\rH^0(S,T_S)=\rH^2(S,T_S)=0$, while $h^1(S,T_S)=20$; see \cite[Proposition~1.1]{DeligneK3}.
A generator of $\omega_S$ is a nondegenerate two-form.
Hence \cref{thm:main-symplectic} recovers unobstructedness over $W$, including in characteristic two, and relative lifting of this form.
Here the usual geometric obstruction space already vanishes; the products below give examples in which it does not.
If $L$ is ample and $c_1^{\mathrm H}(L)\ne0$, Serre duality makes $\lambda_L$ surjective, so \cref{thm:polarized-lift} also gives unobstructed deformations of the polarized surface with its two-form and a smooth projective $W$-lift.
Projectivity of a specified formal lift requires an additional condition; see \cref{thm:fixed-algebraization}.
\end{example}

Moduli spaces of stable sheaves give higher-dimensional examples.
For the following proposition and examples, assume that $k$ is algebraically closed.
If $S$ is a K3 or abelian surface, write $M_H(S,v)$ for the moduli space of Gieseker $H$-stable sheaves with Mukai vector $v=(r,c_1,s)$, where $r$ is the rank and $s=\chi(E)-r$ in the K3 case, while $s=\chi(E)$ in the abelian case.
We put $v^2=c_1^2-2rs$ and call $H$ \emph{$v$-general} if every $H$-semistable sheaf of vector $v$ is stable.
On an abelian surface the determinant is allowed to vary within its numerical class.

\begin{proposition}\label{prop:k3-sheaf-moduli}
Let $p\geq5$, let $S/k$ be a K3 surface, and let $v=(r,c_1(L),s)$ be primitive with $r>0$ and $v^2>0$.
Suppose that $H$ is $v$-general and that $(S,H,L)$ admits a smooth projective lift over $W$.
Then $M=M_H(S,v)$ is a smooth projective symplectic variety of dimension $v^2+2$, and
\[
 \rH^3_{\crys}(M/W)=0,
 \qquad \rH^b(M,\Omega_M^a)=0\quad(a+b=3).
\]
Consequently, \cref{thm:main-symplectic} applies to $M$ and its Mukai two-form, with no bound on $\dim M$.
\end{proposition}
\begin{proof}
The geometric assertions and the relative moduli construction are given in \cite[Proposition~4.4 and its proof]{FuLi}.
The chosen lift of $(S,H,L)$ gives a smooth projective moduli space $\cM/W$ with special fibre $M$; generality of the polarization persists on the geometric generic fibre.
After passage to characteristic zero, this fibre is of K3$^{[n]}$ deformation type, where $2n=v^2+2$.
The Betti-number formula and integral torsion-freeness for Hilbert schemes of K3 surfaces \cite[Theorems~1.1 and~3.1]{Totaro} therefore give
\[
 \rH^3_{\et}(\cM_{\overline K},\mathbb Z_p)=0,
 \qquad \rH^4_{\et}(\cM_{\overline K},\mathbb Z_p)
 \text{ is torsion-free}.
\]
The adjacent degree-four assertion ensures that
$\rH^3_{\et}(\cM_{\overline K},\mathbb Z/p)=0$.
Fontaine--Messing comparison in degree $3\leq p-2$, in the form recalled in \cite[Theorem~0.3]{MinLowRamification}, now gives $\rH^3_{\dR}(M/k)=0$.
By \eqref{eq:uct}, $\rH^3_{\crys}(M/W)/p$ injects into this zero group, so $\rH^3_{\crys}(M/W)=0$ by Nakayama's lemma.
Finally, the lift modulo $p^2$ and the truncated Deligne--Illusie decomposition \cite[Theorem~2.1]{DeligneIllusie} imply
\[
 \sum_{a+b=3}h^b(M,\Omega_M^a)=\dim_k\rH^3_{\dR}(M/k)=0,
\]
since $3<p$.
Thus $(\HD_3)$ holds, and \cref{thm:main-symplectic} applies.
\end{proof}

The unramified lifting hypothesis in \cref{prop:k3-sheaf-moduli} is part of the criterion: the existence of a lift over a ramified extension of $W$ alone does not justify this comparison argument.
The following examples reach the smaller primes by direct cohomological calculations.

\begin{example}[K3 Hilbert squares in odd characteristic]\label{ex:k3-hilbert-square}
Let $S/k$ be a K3 surface and $p>2$.
Its Hilbert square is the stable-sheaf moduli space
\[
 S^{[2]}=M_H(S,(1,0,-1)),\qquad Z\longmapsto\cI_Z,
\]
for any polarization $H$, and carries the Mukai two-form \cite[Proposition~4.4]{FuLi}.
Let $B$ be the blowup of $S\times S$ along the diagonal.
There is a finite degree-two morphism $q:B\to S^{[2]}$.
The blowup formula adds the cohomology of $S$ shifted by $(1,1)$ to that of $S\times S$; it holds integrally for crystalline cohomology and for Hodge cohomology \cite[IV, Theorem~1.1.9, Corollary~1.1.11, and Theorem~1.2.1]{Gros}.
Together with K\"unneth and \cref{ex:k3}, it gives
\[
 \rH^3_{\crys}(B/W)=0,
 \qquad \rH^b(B,\Omega_B^a)=0\quad(a+b=3).
\]
Pullback followed by pushforward is multiplication by two \cite[II, Proposition~4.2.9 and its proof]{Gros}, so pullback is injective in these theories.
The same vanishing therefore holds on $S^{[2]}$.
Its degree-three de Rham cohomology vanishes as well, so $(\HD_3)$ holds.
Thus \cref{thm:main-symplectic} applies, including in characteristic three, without a lifting assumption on the polarized surface.
\end{example}

\begin{example}[Sheaves on abelian surfaces at small primes]\label{ex:abelian-sheaf-moduli}
Let $A/k$ be an abelian surface and $\widehat A=\Pic^0_{A/k}$ its dual abelian variety.
First suppose that $p>2$, that $v=(r,c_1,s)$ is primitive with $r>0$ and $v^2=4$, and that $H$ is $v$-general.
Then $M=M_H(A,v)$ is a smooth projective sixfold with a Mukai two-form.
Its Albanese fibre $F$ is a K3 surface, and base change of the Albanese map by $[2]$ on $A\times\widehat A$ gives a finite \'etale cover
\[
 F\times A\times\widehat A\longrightarrow M
 \quad\text{of degree }2^8;
\]
see \cite[Proposition~6.9(i) and diagram~(50) in its proof]{FuLi}.
To see that $F$ is a K3 surface, note that the smooth proper lift constructed there has a K3 geometric generic fibre; hence $F$ is connected and $\chi(\cO_F)=2$.
Its symplectic form trivializes $\omega_F$, so $h^1(\cO_F)=0$.
By \cref{ex:abelian,ex:k3} and K\"unneth, the covering variety has torsion-free crystalline cohomology and $E_1$-degeneration.
Since $2^8$ is invertible in $W$, normalized trace splits pullback on crystalline cohomology and on the filtered de Rham complex.
Both properties descend to $M$, proving the hypotheses of \cref{thm:main-symplectic}, also when $p=3$.
For instance, $v=(1,0,-2)$ gives $M\simeq A^{[2]}\times\widehat A$.

In every characteristic, including two, $M_H(A,(1,0,-1))\simeq A\times\widehat A$ via $(x,L)\mapsto\cI_x\otimes L$.
Indeed, a rank-one torsion-free sheaf with these invariants is stable, has double dual $L\in\widehat A(k)$ and quotient of length one.
The sum of invariant volume forms from the two surfaces is nondegenerate, and \cref{ex:abelian} gives the cohomological hypotheses of \cref{thm:main-symplectic}.
\end{example}

\subsection{Joint contraction on products}\label{sec:examples}
For forms $\balpha_Y$ on $Y$, let $c_Y^q$ denote the joint contraction map from $\rH^q(Y,T_Y)$ to the sum of the $\rH^q(Y,\Omega_Y^{r_j-1})$.
\begin{lemma}\label{lem:product-detection}
Let $Y_1,\ldots,Y_m$ be smooth proper geometrically connected varieties, each equipped with a finite tuple of forms.
Suppose that $c_{Y_i}^q$ is injective for $0\leq q\leq2$ and every $i$.
Then the pullbacks of all these forms to $X=\prod_iY_i$ jointly detect $\rH^2(X,T_X)$.

If every $Y_i$ has $E_1$-degeneration and torsion-free crystalline cohomology in all degrees, then $X$ has both properties as well.
In this case \cref{thm:main-tuple} applies to the pulled-back tuple in every characteristic.
\end{lemma}
\begin{proof}
Write $Z_i=\prod_{j\ne i}Y_j$.
The tangent bundle splits by factors, and coherent K\"unneth gives
\[
 \rH^2(X,T_X)=\bigoplus_i\bigoplus_{q=0}^2
 \rH^q(Y_i,T_{Y_i})\otimes_k \rH^{2-q}(Z_i,\cO_{Z_i}).
\]
Forms pulled back from $Y_i$ contract to zero on the other tangent factors, and K\"unneth identifies their joint contraction on the displayed summands with $c_{Y_i}^q\otimes\mathrm{id}$.
These maps are injective; for one-forms, the separately indexed targets for the forms keep the tangent factors distinct.

The crystalline K\"unneth theorem and freeness give the integral assertion.
Coherent and de Rham K\"unneth give $E_1$-degeneration on the product by comparing dimensions in each total degree.
\end{proof}

Products $X=\prod_i C_i$ of smooth proper geometrically connected curves of genus at least two have factorwise deformation theory over Artinian $k$-algebras \cite[Theorem~3.3]{BHPS}, although $\rH^2(X,T_X)\ne0$ with at least two factors \cite[Warning~3.5]{BHPS}.
The same splitting holds over $W$ by induction on elementary extensions: $\rH^2(C_i,T_{C_i})=0$ lifts the factors, while $\rH^0(C_i,T_{C_i})=0$ and K\"unneth identify $\rH^1(X,T_X)$ with $\bigoplus_i\rH^1(C_i,T_{C_i})$ and split the lift torsors accordingly.
Relative canonical sections are free and commute with base change, so the chosen one-forms lift to every prescribed deformation and their pullbacks are closed.
These conclusions require no nonhyperellipticity assumption; the following proposition determines when joint detection holds.

\begin{proposition}\label{prop:curve-products}
Let $C_1,\ldots,C_m$ be smooth proper geometrically connected curves of genera $g_i\geq2$.
Assume that each $C_i$ has genus two or is geometrically nonhyperelliptic.
On $X=\prod_iC_i$, take the pullbacks of bases of $\rH^0(C_i,\omega_{C_i})$.
These forms satisfy the hypotheses of \cref{thm:main-tuple} in every characteristic.
Moreover, $\omega_X$ is ample and
\begin{align}
 h^1(X,T_X)&=\sum_i(3g_i-3),\label{eq:curve-tangent}\\
 h^2(X,T_X)&=\sum_i(3g_i-3)\sum_{j\ne i}g_j.
 \label{eq:curve-obstructions}
\end{align}
\end{proposition}
\begin{proof}
The canonical multiplication map
\[
 \rH^0(C_i,\omega_{C_i})\otimes \rH^0(C_i,\omega_{C_i})
 \longrightarrow \rH^0(C_i,\omega_{C_i}^{\otimes2})
\]
is surjective by Max Noether's theorem, including genus two in every characteristic \cite[Theorem~3.2.2]{VZB}.
By Serre duality, surjectivity is precisely the injectivity of
\[
 \rH^1(C_i,T_{C_i})\longrightarrow
 \Hom_k\bigl(\rH^0(C_i,\omega_{C_i}),\rH^1(C_i,\cO_{C_i})\bigr).
\]
In degrees zero and two, the source $\rH^q(C_i,T_{C_i})$ vanishes.

Smooth proper curves have $E_1$-degeneration \cite[Corollary~5.2]{Oda}.
Their crystalline cohomology is torsion-free: the universal-coefficient sequence in degree zero, together with $\rH^0_{\crys}=W$ and $\rH^0_{\dR}=k$, first gives freeness of $\rH^1_{\crys}$, and \cref{lem:duality} then gives freeness of $\rH^2_{\crys}$.
Apply \cref{lem:product-detection}.
The dimension formulas follow from K\"unneth and $h^1(C_i,T_{C_i})=3g_i-3$.
The canonical bundle $\omega_X$ is ample, being the external tensor product of the ample bundles $\omega_{C_i}$.
\end{proof}

\begin{example}\label{rem:quartics}
For two smooth plane quartics $C,D$, the six pulled-back one-forms detect the obstruction space of $X=C\times D$, where
\[
 h^1(X,T_X)=12,\qquad h^2(X,T_X)=36,\qquad h^2(X,\cO_X)=9.
\]
Since $\omega_C\simeq\cO_C(1)$, canonical multiplication is simply multiplication of linear forms into quadrics on $\mathbb P^2$.
No single one-form can detect the $36$-dimensional space through contraction into the $9$-dimensional $\rH^2(X,\cO_X)$.
Thus \cref{thm:main-tuple} recovers classical unobstructedness by joint detection on a variety with ample canonical bundle.

For comparison, let $C$ be hyperelliptic of genus $g\geq3$ and let $D$ satisfy \cref{prop:curve-products}, with genus $h$.
Canonical multiplication on $C$ has cokernel of dimension $g-2$ \cite[\S3.3]{VZB}.
Serre duality and K\"unneth therefore give a kernel of dimension $(g-2)h>0$ for joint contraction by the pulled-back canonical bases on $C\times D$.
The variety and its tuple of forms remain unobstructed: the detection criterion is sufficient but not necessary.
\end{example}

\begin{example}\label{ex:mixed-product}
Let $S$ be a K3 surface, and let $C,D$ satisfy \cref{prop:curve-products}.
On $X=S\times C\times D$, take the two-form from $S$ and bases of one-forms from $C$ and $D$.
Contraction with the K3 form is an isomorphism of tangent and cotangent bundles, so \cref{lem:product-detection} applies, and both the tuple and the underlying variety are unobstructed over $W$ in every characteristic.

The K3 form detects the summands from $T_S$, and the curve forms those from $T_C$ and $T_D$; neither subcollection detects all of $\rH^2(X,T_X)$.
This illustrates joint detection by forms of different degrees on a variety whose nontrivial canonical bundle is pulled back from the ample canonical bundle of $C\times D$.
\end{example}

\Needspace{9\baselineskip}
\section{Polarizations and projective lifts}\label{sec:formal-lifts}
\subsection{Lifting a polarization and algebraization}
We will use the following algebraization argument throughout this section.
A smooth proper adic formal scheme over $\Spf W$ carrying an invertible sheaf ample on the special fibre admits a projective algebraization with this sheaf \cite[Theorem~5.4.5]{EGAIII1}.
The algebraization is smooth along the special fibre by formal smoothness.
Its nonsmooth locus is proper over $W$, so it would meet the special fibre if nonempty.
Coherent formal GAGA algebraizes compatible relative forms, and closedness follows because their derivatives vanish modulo every $p^n$ in a finite, $p$-adically separated module of global sections.
\begin{proposition}\label{prop:algebraization}
Assume the hypotheses of \cref{thm:main-tuple}.
Suppose also that $X$ is projective and $\rH^2(X,\cO_X)=0$, and let $L$ be an ample line bundle on $X$.
Then deformations of $(X,\balpha,L)$ are unobstructed, and forgetting $L$ is formally smooth on discrete Artinian bases.
Moreover, every compatible formal lift of $(X,\balpha)$ over $W$ is the completion of a smooth projective $W$-scheme carrying closed relative lifts of the forms and a lift of $L$.
\end{proposition}
\begin{proof}
On a prescribed lift across an elementary extension with kernel $I$, the exact sequence of units puts the obstruction to lifting the line bundle in
$I\otimes_k\rH^2(X,\cO_X)=0$ \cite[\href{https://stacks.math.columbia.edu/tag/0C6R}{Tag~0C6R}]{stacks-project}.
Ampleness persists across nilpotent thickenings, so factorization gives relative formal smoothness.
Unobstructedness follows from \cref{thm:main-tuple}.
Lifting $L$ recursively with restriction identifications along the prescribed $W_n$-lifts gives the invertible sheaf needed in the algebraization argument above.
\end{proof}

In particular, a projective variety of dimension at least three with trivial canonical bundle and $\rH^2(X,\cO_X)=0$ has a smooth projective $W$-lift whenever it satisfies the hypotheses of \cref{thm:main-volume}.

\subsection{Choosing a lift that preserves a polarization}
\label{sec:algebraization}
We replace the vanishing assumption in \cref{prop:algebraization} by surjectivity of $\lambda_L$, allowing the geometric lift to vary; prescribed formal lifts are treated separately below.

\begin{proof}[Proof of \cref{thm:polarized-lift}]
Let $A'\surj A$ be an elementary extension with kernel $I$, and let $(Y,L_A)$ deform $(X,L)$ over $A$.
Choose a marked smooth proper lift $Y'/A'$ using \cref{thm:main-tuple}.
The exact sequence of units gives a complete obstruction
\[
 o_{Y'}(L_A)\in \rH^2(X,\cO_X)\otimes_k I
\]
to extending $L_A$ to $Y'$; see \cite[\href{https://stacks.math.columbia.edu/tag/0C6R}{Tag~0C6R}]{stacks-project}.
Changing the marked geometric lift by $\xi\in \rH^1(X,T_X)\otimes_k I$ changes this obstruction by
\begin{equation}\label{eq:polarization-variation}
 o_{Y'_\xi}(L_A)-o_{Y'}(L_A)=(\lambda_L\otimes_k I)(\xi),
\end{equation}
for compatible choices of signs.

To verify this also in mixed characteristic, choose affine trivializations of $L_A$, with lifted geometric and line-bundle transition maps $g'_{ij}$ and $h'_{ij}$.
The obstruction is represented by $h'_{ij}\,g'_{ij}(h'_{jk})\,(h'_{ik})^{-1}\in1+I\cO_{Y'}$.
Replacing $g'_{ij}$ by $(1+\theta_{ij})g'_{ij}$ for a \v Cech cocycle representing $\xi$ changes this discrepancy, under $1+I\cO_{Y'}\simeq I\otimes_k\cO_X$, by
\[
 \frac{\theta_{ij}(h_{jk})}{h_{jk}}
 =\theta_{ij}\lrcorner d\log(h_{jk}).
\]
Here all coefficients multiplying $I$ reduce to $X$, since $\mi_{A'}I=0$.
This proves \eqref{eq:polarization-variation}; compare also \cite[\S1.12 and Corollary~1.14]{OgusK3}.

Since $\lambda_L$ is surjective, we may choose $\xi$ to cancel $o_{Y'}(L_A)$, and then $(Y,L_A)$ lifts.
If prescribed closed forms are also part of the data, the relative formal smoothness in \cref{thm:main-tuple} lifts them to this modified geometric lift.
Factoring an arbitrary Artinian surjection into elementary extensions proves both unobstructedness assertions.

Choosing compatible lifts over the $W_n$ gives a proper formal scheme carrying a lift of $L$ and the forms.
The algebraization argument at the start of this section applies.
\end{proof}

\begin{remark}\label{rem:polarized-scope}
The proof chooses the geometric lift at each step, and it does not algebraize every prescribed formal lift.
Indeed, the tangent image of $\Def_{(X,L)/W}\to\Def_{X/W}$ is $\ker\lambda_L$, so this morphism is not formally smooth when $\lambda_L\ne0$.
\end{remark}

\subsection{A prescribed formal lift}
Let $\fX$ be a smooth proper adic formal scheme over $\Spf W$ with special fibre $X$, and put $X_m=\fX\times_{\Spf W}\Spec(W/p^m)$.
Write
\[
 \begin{gathered}
 \rH^2_{\dR}(\fX/W)
 =\HH^2(\fX,\widehat\Omega_{\fX/W}^{\bullet}),\\
 F^1\rH^2_{\dR}
 =\im\bigl(\HH^2(\fX,F^1\widehat\Omega^{\bullet})
             \longrightarrow \rH^2_{\dR}(\fX/W)\bigr).
 \end{gathered}
\]
Here the differential forms are continuous, and the filtration is the stupid filtration of their de Rham complex.
Crystalline comparison gives an isomorphism
\[
 \comp_{\fX}:\rH^2_{\crys}(X/W)[1/p]
       \iso\rH^2_{\dR}(\fX/W)[1/p].
\]
The filtration step $F^1$ depends on the chosen lift.

\begin{proposition}\label{prop:fixed-line-bundle}
For $L\in\Pic(X)$, the following are equivalent:
\begin{enumerate}
\item Some $L^{\otimes p^N}$ extends to an invertible sheaf on $\fX$.
\item $\comp_{\fX}(c_1^{\crys}(L))$ belongs to $F^1\rH^2_{\dR}(\fX/W)[1/p]$.
\end{enumerate}
More precisely, let $p^t$ annihilate the torsion of the finite $W$-module $\rH^2(\fX,\cO_{\fX})$.
If \textup{(ii)} holds, then $L^{\otimes p^t}$ extends for $p>2$, and $L^{\otimes 2^{t+1}}$ extends for $p=2$.
\end{proposition}
\begin{proof}
Set $a=1$ for $p>2$ and $a=2$ for $p=2$.
Choose $L_a$ on $X_a$ extending $L^{\otimes p^{a-1}}$.
For $a=1$ this is $L$ itself. For $a=2$ the obstruction to lifting $L$ to $X_2$ lies in $\rH^2(X,\cO_X)$ and is killed by two, so $L^{\otimes2}$ lifts.

The logarithm identifies $1+p^a\cO_{\fX}$ with $p^a\cO_{\fX}$.
The exact sequence of units for $X_a\subset\fX$ therefore gives
\begin{equation}\label{eq:log-obstruction}
 \Pic(\fX)\longrightarrow\Pic(X_a)
 \xrightarrow{\delta_a}\rH^2(\fX,p^a\cO_{\fX}).
\end{equation}
Let $\pi$ denote projection from rational de Rham cohomology to coherent cohomology in degree two.
The logarithmic boundary satisfies
\[
 \delta_a(L_a)\otimes 1 =
 p^{a-1}\pi\bigl(\comp_{\fX}(c_1^{\crys}(L))\bigr)
 \quad\text{in }\rH^2(\fX,\cO_{\fX})[1/p],
\]
where the left side uses the inclusion $p^a\cO_{\fX}\subseteq\cO_{\fX}$.
For $a=1$ this is the logarithmic description of the crystalline Chern class \cite[Lemma~3.2.7]{LiuLift}. For $a=2$ use the comparison for the intermediate thickening in the proof of \cite[Theorem~4.2.1]{LiuLift} and $L_2|_X=L^{\otimes 2}$.
The triangle $F^1\widehat\Omega^\bullet\to\widehat\Omega^\bullet\to\cO_{\fX}$ gives $\ker\pi=F^1\rH^2_{\dR}(\fX/W)[1/p]$ without any degeneration assumption.

Under \textup{(ii)}, $\delta_a(L_a)$ is therefore torsion.
By flatness, $p^a\cO_{\fX}\simeq\cO_{\fX}$, whose coherent cohomology is finite over $W$ \cite[Theorem~3.4.2]{EGAIII1}.
Thus $p^t\delta_a(L_a)=0$, so $L_a^{\otimes p^t}$ extends by \eqref{eq:log-obstruction}.
It restricts to $L^{\otimes p^{t+a-1}}$ on $X$, as claimed.
Conversely, the de Rham Chern class of a lift of $L^{\otimes p^N}$ lies in $F^1$, and compatibility with crystalline Chern classes gives \textup{(ii)} after division by $p^N$.
\end{proof}

\begin{theorem}\label{thm:fixed-algebraization}
Suppose the special fibre $X$ is projective.
Then $\fX$ is the completion of a smooth projective $W$-scheme if and only if there is an ample $L\in\Pic(X)$ such that
\begin{equation}\label{eq:ample-hodge-class}
 \comp_{\fX}(c_1^{\crys}(L))
          \in F^1\rH^2_{\dR}(\fX/W)[1/p].
\end{equation}
In that case, every compatible closed relative form on $\fX$ algebraizes.
In particular, every such $\fX$ with $\rH^2(\fX,\cO_{\fX})[1/p]=0$ is projectively algebraizable.
\end{theorem}
\begin{proof}
Under \eqref{eq:ample-hodge-class}, \cref{prop:fixed-line-bundle} supplies an invertible sheaf whose special-fibre restriction is a positive tensor power of $L$, hence ample.
The algebraization argument at the start of this section gives a smooth projective scheme and algebraizes the closed forms.
Conversely, restrict a relatively ample line bundle on a projective algebraization and use the necessity in \cref{prop:fixed-line-bundle}.
If the rational second coherent cohomology vanishes, de Rham projection is zero, so its kernel $F^1$ contains every degree-two crystalline class after comparison.
\end{proof}

\begin{corollary}\label{cor:canonical-algebraization}
Let $X/k$ be smooth and proper.
If either $\omega_X$ or $\omega_X^{-1}$ is ample, every smooth proper formal lift $\fX/\Spf W$ of $X$ has a smooth projective algebraization.
Compatible closed relative forms on $\fX$ algebraize as well.
\end{corollary}
\begin{proof}
The relative canonical bundle $\omega_{\fX/W}=\det\widehat\Omega^1_{\fX/W}$ or its inverse restricts to an ample line bundle on $X$.
Apply the same algebraization argument.
\end{proof}

For example, every prescribed smooth proper formal lift of a product of curves in \cref{prop:curve-products} is projectively algebraizable.
With two or more factors, $\rH^2(X,\cO_X)$ is nonzero, so this does not follow from \cref{prop:algebraization}; instead, the canonical line bundle lifts to every deformation, whether or not $\lambda_{\omega_X}$ is surjective.

\section{Crystalline torsion: a refinement and two examples}\label{sec:torsion}\label{sec:selective}
To obstruct a symplectic pair, a period obstruction must lie in the image of the filtered tangent morphism.
We describe this restriction and give two examples in characteristic three with degree-three torsion and opposite deformation behaviour.
Throughout this section, $(X,\sigma)$ is a smooth proper symplectic pair over $k$, and
\[
 \begin{gathered}
 D=\RG_{\crys}(X/W)\LT_Wk\simeq\RG(X,\Omega_X^\bullet),\\
 T=\rH^3_{\crys}(X/W)_{\tors}.
 \end{gathered}
\]
We assume that $\sigma$ is closed; this follows automatically from $(\HD_3)$ whenever that condition is imposed below.

\subsection{The support of coefficient boundaries}
Reduction and universal coefficients give a canonical injection
\begin{equation}\label{eq:torsion-reduction}
 T/pT\into \rH^3_{\crys}(X/W)/p\rH^3_{\crys}(X/W)\into \rH^3(D).
\end{equation}
Indeed, $\rH^3_{\crys}(X/W)/T$ is free, so $T\cap p\rH^3_{\crys}(X/W)=pT$.
Let $S\subset \rH^3(D)$ denote the image of \eqref{eq:torsion-reduction}.
Thus $S\simeq T/pT$, and $S$ is defined without choosing a decomposition of the crystalline complex.

\begin{lemma}\label{lem:torsion-boundary-support}
For every elementary extension $A'\surj A$ in $\Art_W$, with kernel $I$, the coefficient boundary satisfies
\[
 \im\bigl(\partial_{A'/A}:\rH^2(\RG_{\crys}(X/W)\LT_WA)
        \longrightarrow \rH^3(D)\otimes_kI\bigr)
       \subset S\otimes_kI.
\]
\end{lemma}
\begin{proof}
Apply the Smith decomposition in the proof of \cref{prop:linear-period-hull} with $r=2$.
In the complement where $d^2=0$, all degree-two cycles lift.
On a block $[W\xrightarrow{p^a}W]$ in degrees two and three the boundary is
\[
 A[p^a]\longrightarrow I,\qquad x\longmapsto p^a\widetilde x
\]
for any lift $\widetilde x\in A'$, independently of the lift since $pI=0$.
The upper term reduces into the canonical subspace $S$ of \eqref{eq:torsion-reduction}, giving the claim.
\end{proof}

\subsection{The selective obstruction space}
Write
\[
 \begin{gathered}
 O_\sigma=\rH^3(F^1D),\qquad
 j_i:\rH^i(F^1D)\longrightarrow \rH^i(D),\\
 e_i:\rH^i(D)\longrightarrow \rH^i(X,\cO_X).
 \end{gathered}
\]
Here $F^aD=\RG(X,F^a\Omega_X^\bullet)$ uses the Hodge filtration, and $e_i$ is induced by projection to form degree zero.
By \cref{thm:tangent}, $O_\sigma$ is the complete obstruction space of $\sF_{\sigma}$.
Set $O_{\sel}=j_3^{-1}(S)$.

\begin{proposition}\label{prop:selective-obstruction}
Every pair obstruction over a divided-power elementary extension with kernel $I$ belongs to $O_{\sel}\otimes_kI$.
There is a canonical exact sequence
\begin{equation}\label{eq:selective-sequence}
 0\longrightarrow\operatorname{coker}(e_2)
 \longrightarrow O_{\sel}
 \xrightarrow{j_3}\ker(e_3|_S)\longrightarrow0.
\end{equation}
Under $(\HD_3)$, $j_3$ identifies this space with $S\cap F^1\rH^3(D)$, where $F^1\rH^3(D)=\im j_3$.
\end{proposition}
\begin{proof}
By \cref{prop:ob-comparison}, the image of the complete pair obstruction is the coefficient boundary of its period.
\Cref{lem:torsion-boundary-support} therefore places it in $S\otimes_kI$, proving the first assertion.
The triangle $F^1D\to D\to\RG(X,\cO_X)$ identifies $\ker j_3$ with $\operatorname{coker}(e_2)$ and $\im j_3$ with $\ker e_3$.
Taking the inverse image of $S$ gives \eqref{eq:selective-sequence}.
Under $(\HD_3)$, \cref{lem:local-strictness} makes $j_3$ injective, so its restriction identifies $O_{\sel}$ with the stated intersection.
\end{proof}

\begin{corollary}\label{cor:selective-btt}
Assume $(\HD_3)$ and
\begin{equation}\label{eq:selective-zero}
 S\cap F^1\rH^3_{\dR}(X/k)=0.
\end{equation}
Then $\Def_{(X,\sigma)/W}$ and $\Def_{X/W}$ are unobstructed over $W$, and forgetting the form is formally smooth on discrete Artinian bases.
This holds for every prime $p$.
\end{corollary}
\begin{proof}
By \cref{prop:selective-obstruction} and completeness, every obstruction across a divided-power elementary extension vanishes.
For $p=2$, \cref{prop:joint-w2} gives a smooth proper lift $Y/W_2(k)$.
The extension $W_2(k)\surj k$ is elementary in $\Art_W$, so \cref{lem:torsion-boundary-support} puts $\beta[\sigma]$ in $S$.
The Bockstein square of \cref{lem:fixed-w2-form-lift} puts it in $F^2\rH^3(D)\subseteq F^1\rH^3(D)$.
It vanishes by \eqref{eq:selective-zero}, so that lemma lifts $\sigma$ to a closed form on $Y$, still nondegenerate by Nakayama.

Now \cref{thm:BT} applies over infinite $k$.
For finite $k$, the torsion reduction and the Hodge filtration commute with extension to $\kk$ by flat base change.
Thus \eqref{eq:selective-zero} persists and the complete obstructions descend as in the proof of \cref{thm:main-tuple}.
Finally, \cref{lem:local-strictness} gives $\rH^2(F^1D)\surj\rH^1(X,\Omega_X^1)\simeq\rH^1(X,T_X)$, so \cref{lem:hull} proves both remaining assertions.
\end{proof}

Taking $T=0$ recovers \cref{thm:main-symplectic}.
On the other hand, nonzero $O_{\sel}$ does not by itself exhibit an actual obstruction.
We give a useful test for \eqref{eq:selective-zero}.

\begin{lemma}\label{lem:bijective-torsion-transverse}
Let $X$ be a smooth proper scheme over a perfect field of characteristic $p$.
If crystalline Frobenius is bijective on $T=\rH^3_{\crys}(X/W)_{\tors}$, then
\[
 S\cap F^1\rH^3_{\dR}(X/k)=0.
\]
\end{lemma}
\begin{proof}
The reduction of crystalline Frobenius is induced on the de Rham complex by $f\mapsto f^p$ in form degree zero and by zero in positive form degrees, with the corresponding Frobenius twist on the coefficient field understood.
This is functorial derived base change; it does not replace derived reduction by reduction of an individual crystalline cohomology group.
In particular, it kills the image of $\rH^3(F^1D)$.
On the canonical torsion reduction $S\simeq T/pT$, it is the reduction of Frobenius on $T$ and is therefore bijective, because the universal-coefficient injection $\rH^3_{\crys}(X/W)/p\into \rH^3(D)$ is Frobenius-equivariant, even when $\rH^4_{\crys}(X/W)$ has torsion.
A vector in the stated intersection is thus killed by this map and lies in a subspace on which the map is injective, so it is zero.
\end{proof}

\subsection{Two projective examples with crystalline torsion}
\label{sec:torsion-examples}
Both examples admit projective symplectic $W$-lifts. Only one has unobstructed deformations.
Throughout these examples, $k=\overline{\mathbb F}_3$ and $W=W(k)$.
For a smooth proper $k$-scheme $V$, write
\[
 b_i(V)=\dim_K\rH^i_{\crys}(V/W)[1/3],\qquad
 t_i(V)=\dim_k\rH^i_{\crys}(V/W)[3].
\]
Universal coefficients give
\[
 \dim_k\rH^i_{\dR}(V/k)=b_i(V)+t_i(V)+t_{i+1}(V).
\]
Write $\Phi$ for crystalline Frobenius, with its semilinearity over Witt-vector Frobenius understood, and $C_3$ for the cyclic group of order three, whose generator acts by the indicated automorphism in each construction.

We use the elliptic scheme
\[
 \cE/\mathbb Z_3:\quad y^2+xy+y=x^3,
 \qquad P=(0,0).
\]
Its discriminant is $-26$.
The tangent line $y=0$ meets the cubic with multiplicity three at $P$, so $P$ has order three.
Moreover, the points $0,P,2P=(0,-1)$ remain distinct modulo three.
We also write $\cE$ for its base change to $W$, and $E$ for its special fibre.
The three distinct torsion points show that $E$ is ordinary.
Put $C_E=E/\langle P\rangle$.

Both quotients $Z$ below are Bloch--Kato ordinary.
For relative Frobenius $F$ let $B^r$ and $Z^r$ denote the exact and closed forms in $F_*\Omega^r$, respectively.
Exact forms commute with \'etale pullback. For the cover $A\to Z$ by an ordinary abelian variety, the Cartan--Leray spectral sequence
\[
 \rH^a(C_3,\rH^b(A,B^r_{A/k}))\Longrightarrow\rH^{a+b}(Z,B^r_{Z/k})
\]
has zero second page for $r\geq1$ \cite[Definition~8.8]{BT}.
In particular, $F_*\Omega_Z^r/Z^r=B^{r+1}$ has zero cohomology in every degree.
Hence $\bigoplus_r Z^r[-r]\to F_*\Omega_Z^\bullet$ induces an isomorphism on the $E_1$-pages for the filtrations by form degree.
Since the source has zero differential, the Hodge--de Rham spectral sequence of $Z$ degenerates at $E_1$.

All quotients below arise from free actions on abelian schemes over $W$.
They are smooth and proper, and projectivity follows by tensoring an ample bundle over its finite group orbit and descending the resulting linearized ample bundle.
For both crystalline cohomology and relative Hodge cohomology, pullback followed by trace is multiplication by three, and the corresponding groups on the abelian cover are $W$-free.
Hence three kills all torsion in the crystalline and relative Hodge groups of either quotient.

We use a common Hodge calculation for the two quotients.
In each case a map $f:Z\to C_E$ becomes a product with abelian fibre $F_0$ after pullback along $E\to C_E$, and this pullback is the cover $A\to Z$.
Let $M=\rH^0(A,\Omega_A^1)$ and $N=\rH^1(F_0,\cO_{F_0})$ with their descent actions.
Translations act trivially on these spaces.
For a $k[C_3]$-module $U$ write $\nu(U)=\dim_k U^{C_3}$ and let $\cV_U$ be its associated bundle on $C_E$.
Descent of global sections gives $h^0(\cV_U)=\nu(U)$ since $E$ is proper and connected.
The bundle has degree zero, so Riemann--Roch gives $h^1(\cV_U)=\nu(U)$ as well.

In both cases the action on the product over $E$ is given on $F_0$ by a fixed group automorphism followed by a translation that can vary with the base point.
Only the group automorphism affects the descent of $\rH^b(F_0,\cO_{F_0})=\wedge^bN$.
The translation-invariant trivialization of $\Omega^1_A$ gives $\Omega_Z^a\simeq f^*\cV_{\wedge^a M}$, while coherent base change on the product gives $R^bf_*\cO_Z\simeq\cV_{\wedge^bN}$.
By the projection formula and Leray over the curve $C_E$,
\begin{equation}\label{eq:quotient-hodge}
 h^b(Z,\Omega_Z^a)
 =\nu(\wedge^a M\otimes\wedge^b N)
 +\nu(\wedge^a M\otimes\wedge^{b-1} N),
\end{equation}
with $\wedge^{-1}N=0$.
Write $J_i=k[t]/(t^i)$ for $1\leq i\leq3$, with $t=g-1$.
Here $\nu(J_i)=1$, $\wedge^2 J_2=J_1$ and $J_3=k[C_3]$.
Moreover $J_2\otimes J_2\simeq J_3\oplus J_1$, since $g-1$ has nonzero square on $\operatorname{Sym}^2J_2$.
\subsection{An obstructed fourfold admitting a projective lift}
\label{sec:torsion-obstructed-fourfold}
Let $g$ act on $\cE^4$ by translation by $P$ on the first factor, by
\[
 R=\begin{pmatrix}0&-1\\1&-1\end{pmatrix}
\]
on the second and third factors, and by the identity on the fourth.
Since $R^3=1$, this defines an order-three action.
Each nonidentity element translates the first factor by a nonzero section, so the action is free over $W$.
Put
\[
 \cY=\cE^4/\langle g\rangle,\qquad Y=\cY_k.
\]
For a generating invariant differential $\omega$ on $\cE$, let $\omega_i$ denote its pullback from the $i$th factor.
The form
\[
 \widetilde\sigma_Y=
 \omega_1\wedge\omega_4+\omega_2\wedge\omega_3
\]
is invariant, closed and nondegenerate; invariance on the middle factors follows from $\det R=1$.
It therefore descends to a relative symplectic form on $\cY$, and we write $\sigma_Y$ for its reduction.

\Needspace{12\baselineskip}
\begin{proposition}\label{prop:torsion-obstructed-fourfold}
The smooth projective symplectic fourfold $(Y,\sigma_Y)$ satisfies
\[
 \rH^2_{\crys}(Y/W)_{\tors}\simeq(W/3)^{\oplus2},\qquad
 \rH^3_{\crys}(Y/W)_{\tors}\simeq(W/3)^{\oplus6}.
\]
Both $\Def_{Y/W}$ and $\Def_{(Y,\sigma_Y)/W}$ are obstructed over $W$.
More precisely, three linearly independent geometric obstruction directions are realized on an elementary extension with one-dimensional kernel.
Nevertheless, the pair has the projective symplectic lift $\cY/W$ just constructed.
\end{proposition}
\begin{proof}
Projection to the first factor induces $Y\to C_E$.
After the base change $E\to C_E$ it is the product with the last three elliptic factors, with total space $E^4$.
Since $R$ reduces to a single nontrivial unipotent block, \eqref{eq:quotient-hodge} applies with
\[
 M=J_1^{\oplus2}\oplus J_2,\qquad N=J_1\oplus J_2.
\]
The invariant dimensions of $\wedge^bN$ are $1,2,2,1$ for $0\leq b\leq3$, giving
\begin{equation}\label{eq:torsion-fourfold-hodge}
 (h^i(\cO_Y))_{i=0}^4=(1,3,4,3,1).
\end{equation}
We have $\wedge^2M\simeq J_1^{\oplus2}\oplus J_2^{\oplus2}$ and
$M\otimes N\simeq J_1^{\oplus3}\oplus J_2^{\oplus3}\oplus J_3$.
Hence
\begin{equation}\label{eq:torsion-fourfold-oneforms}
 h^0(\Omega_Y^1)=3,\qquad h^0(\Omega_Y^2)=4,\qquad
 h^1(\Omega_Y^1)=7+3=10.
\end{equation}

In the rational degree-one cohomology of the cover, the trivial character has multiplicity four and each nontrivial character of $C_3$ has multiplicity two.
Rational descent and exterior powers therefore give $b_1(Y)=4$ and $b_2(Y)=\binom42+2\cdot2=10$.
Hodge degeneration gives de Rham dimensions $6$ and $4+10+4=18$ in degrees one and two.
Since $t_1(Y)=0$ by universal coefficients in degree zero, the dimension formula gives $t_2(Y)=2$ and $t_3(Y)=6$.
Since the trace argument above shows that the torsion is killed by three, this proves the asserted modules.

To prove actual obstructedness, put $Q_i=\rH^i(\cY,\Omega^1_{\cY/W})$.
These modules also have torsion killed by three.
After extending the generic field to contain a primitive cube root of unity, let $\chi$ be a nontrivial character of $C_3$.
On the generic fibre of the cover, both invariant one-forms and $\rH^1(\cO)$ have characters $1^{\oplus2}\oplus\chi\oplus\chi^{-1}$.
Therefore
\[
 \operatorname{rank}Q_0=2,\qquad
 \operatorname{rank}Q_1=4+1+1=6.
\]
Since $Q_0$ is torsion-free, coherent universal coefficients, \eqref{eq:torsion-fourfold-oneforms}, and $h^0(\Omega_Y^1)=3$ give
\[
 \dim Q_1[3]=3-2=1,\qquad
 \dim Q_2[3]=10-6-1=3.
\]
It follows that $(Q_2)_{\tors}=(W/3)^{\oplus3}$.
Contraction with $\widetilde\sigma_Y$ identifies this module with $\rH^2(\cY,T_{\cY/W})_{\tors}$.

Let $\cY_2=\cY\times_W W_2$.
The coefficient Bockstein
\[
 \delta:\rH^1(Y,T_Y)\longrightarrow \rH^2(Y,T_Y)
\]
for $0\to T_Y\to T_{\cY_2/W_2}\to T_Y\to0$ factors as the universal-coefficient surjection onto $\rH^2(\cY,T_{\cY/W})[3]$, followed by its reduction into $\rH^2(Y,T_Y)$.
Its image is therefore the canonical reduction of $\rH^2(\cY,T_{\cY/W})[3]$.
This reduction is injective since the torsion has exponent three, so $\operatorname{rank}\delta=3$.

Choose a first-order deformation with tangent $\xi$ and glue it to the fixed lift $\cY_2$ over
\[
 A=W_2\times_k k[\epsilon]/\epsilon^2.
\]
The map
\[
 A'=W_2[\epsilon]/\epsilon^2\longrightarrow A
\]
is an elementary extension with kernel $k\cdot3\epsilon$.
A lift over $A'$ would extend $\xi$ to a square-zero deformation of $\cY_2$, hence lift its class to $\rH^1(\cY_2,T_{\cY_2/W_2})$.
Its complete obstruction is exactly $\delta(\xi)$.
Moreover, a reduction isomorphism over $A$ identifies the $W_2$-restriction of any proposed lift with $\cY_2$, so the necessity just proved applies to every lift in the absolute deformation functor, including lifts without a separately chosen $W_2$-marking.
Every vector in the three-dimensional image of $\delta$ is therefore realized as an actual geometric obstruction on this extension.

Finally, by contraction and the ordinary Cartan formula, the tangent object of the pair is identified with $\RG(Y,F^1\Omega_Y^\bullet)[2]$; this identification uses only changes of local coordinates and forms.
Hodge degeneration and \cref{lem:local-strictness} make its tangent map
\[
 \HH^2(Y,F^1\Omega_Y^\bullet)
 \longrightarrow \rH^1(Y,\Omega_Y^1)
                 \simeq \rH^1(Y,T_Y)
\]
surjective.
Choose a pair tangent above $\xi$ and glue it to the fixed $W_2$ pair.
If $\delta(\xi)\ne0$, this pair cannot lift over $A'$ because its underlying variety cannot lift.
This proves both obstructedness assertions using ordinary coherent deformation theory.
\end{proof}

Together with the degeneration proved in \cref{sec:torsion-examples}, this proves \cref{thm:main-obstructed-fourfold}.
\subsection{An unobstructed sixfold with nonzero torsion}
\label{sec:torsion-unobstructed-sixfold}
The second construction changes the integral representation on the cover while retaining its ordinary elliptic factors.
Define
\[
 \cB=\cE^3/\langle(P,P,P)\rangle,
 \qquad Q=[(P,0,0)]\in\cB(W),\qquad
 \cA=\cB^2.
\]
Let $\rho$ cyclically permute the three coordinates.
It preserves the diagonal subgroup and hence acts on $\cB$.
Set
\[
 g(b_1,b_2)=(\rho b_1+Q,\rho b_2).
\]
The norm $Q+\rho Q+\rho^2Q$ is the class of $(P,P,P)$, which is zero; thus $g^3=1$.
The sum map $s:\cB\to\cE$ descends because $3P=0$, and it satisfies $s(\rho b+Q)=s(b)+P$.
Both nonidentity powers of $g$ therefore act freely.
Put $\cX=\cA/\langle g\rangle$ and $X=\cX_k$.
The abelian variety $B=\cB_k$ is ordinary because it is isogenous to $E^3$.

Let $\alpha_{j,i}$, with $j=1,2$ and $i=0,1,2$, be the invariant differentials on the two copies of $\cB$ which pull back to the coordinate differentials on $\cE^3$.
They exist because the isogeny is \'etale.
The form
\[
 \widetilde\sigma_X=\sum_{i=0}^2
                   \alpha_{1,i}\wedge\alpha_{2,i}
\]
is invariant, closed and nondegenerate, and it descends to $\cX$.
We write $\sigma_X$ for its reduction.

\begin{proposition}\label{prop:torsion-unobstructed-sixfold}
The smooth projective symplectic sixfold $(X,\sigma_X)$ satisfies
\[
 \rH^2_{\crys}(X/W)_{\tors}\simeq(W/3)^{\oplus2},\qquad
 \rH^3_{\crys}(X/W)_{\tors}\simeq(W/3)^{\oplus2}.
\]
Crystalline Frobenius is bijective on the latter module.
Both $\Def_{X/W}$ and $\Def_{(X,\sigma_X)/W}$ are unobstructed over $W$, and forgetting the form is formally smooth on discrete Artinian bases.
\end{proposition}
\begin{proof}
We give the Hodge and integral representation calculations needed for the conclusion.
Let $I=\ker(\mathbb Z_3[C_3]\to\mathbb Z_3)$ be the augmentation lattice and put $\mathbf e=(1,1,1)$.
On \'etale Tate modules the isogeny $E^3\to B$ adjoins $\mathbf e/3$ to $\mathbb Z_3^{\oplus3}$.
Taking dual lattices gives, equivariantly,
\[
 \rH^1_{\et}(B,\mathbb Z_3)=
 \{(x_i)\in\mathbb Z_3^{\oplus3}:\textstyle\sum_i x_i\in3\mathbb Z_3\}
 =I\oplus\mathbb Z_3\mathbf e.
\]
The last decomposition follows by subtracting $(\sum_i x_i)/3$ times $\mathbf e$.
The sum map $s:B\to E$ has the section $x\mapsto[(x,0,0)]$, so $B\simeq E\times B_0$ for $B_0=\ker s$.
Pullback from $E$ is the primitive summand $\mathbb Z_3\mathbf e$, and therefore $\rH^1_{\et}(B_0,\mathbb Z_3)=I$ as a $C_3$-lattice.

For an ordinary abelian variety, its unit-root crystalline summand is $\rH^1_{\et}(-,\mathbb Z_3)\otimes_{\mathbb Z_3}W$; reduction of this summand maps isomorphically to $\rH^1(\cO)$.
These identifications are compatible with endomorphisms \cite{Oda,IllusieDRW}.
Since $I/3I=J_2$, we obtain
\[
 \rH^1(B,\cO_B)=J_1\oplus J_2,\qquad
 \rH^1(B_0,\cO_{B_0})=J_2.
\]
The map $X\to C_E$ induced by $s$ on the first factor pulls back along $E\to C_E$ to $A=B^2\to E$.
The section $u(x)=[(x,0,0)]$ of $s$ identifies $A$ with $E\times B_0\times B$.
In these coordinates the action on the fibre over $x$ is
\[
 (b_0,b)\longmapsto
 (\rho b_0+\rho u(x)+Q-u(x+P),\rho b).
\]
The translation term belongs to $B_0$ and acts trivially on coherent cohomology.
On one-forms of the cover, $\rho$ permutes the coordinate differentials in each factor.
Thus in \eqref{eq:quotient-hodge}
\[
 M=J_3^{\oplus2},\qquad N=J_1\oplus J_2^{\oplus2}.
\]
We have $\nu(N)=3$ and $\wedge^2N\simeq J_1^{\oplus3}\oplus J_2^{\oplus2}\oplus J_3$, so $\nu(\wedge^2N)=6$.
Also $\wedge^2M\simeq J_3^{\oplus5}$ by the free orbits on pairs of basis vectors, and $M\otimes N\simeq J_3^{\oplus10}$ since a regular module tensored diagonally with $N$ is free of rank $\dim_k N$.
Hence
\[
 h^1(\cO_X)=4,\quad h^2(\cO_X)=9,\quad
 h^0(\Omega_X^1)=2,\quad h^1(\Omega_X^1)=10+2=12,\quad h^0(\Omega_X^2)=5.
\]
Rationally, $\rH^1_{\crys}(A/W)[1/3]$ is a sum of four regular representations.
The invariant part in exterior degree two has dimension $\binom42+4\cdot4=22$; hence $b_1(X)=4$ and $b_2(X)=22$.
Hodge degeneration gives de Rham dimensions $6$ and $9+12+5=26$ in degrees one and two.
As above, $t_1(X)=0$, and the dimension formula gives $t_2(X)=t_3(X)=2$.
Since the trace argument shows that the torsion is killed by three, this proves the asserted crystalline modules.

It remains to determine Frobenius on degree-three torsion.
The ordinary connected--\'etale decomposition gives a $C_3$-stable integral decomposition
\[
 \rH^1_{\crys}(A/W)=U\oplus V,
 \qquad \Phi_U\text{ bijective},\qquad
 \Phi_V=3\Psi_V\text{ with }\Psi_V\text{ bijective}.
\]
Translations act trivially on cohomology, and the linear action preserves this canonical decomposition.
The ordinary Hodge filtration identifies $V/3V$ with $\rH^0(A,\Omega_A^1)$.
Lifting two regular generators of this last representation gives a map $W[C_3]^{\oplus2}\to V$ that is an isomorphism modulo three, so Nakayama and equality of ranks show that $V\simeq W[C_3]^{\oplus2}$.

Crystalline \'etale descent along $A\to X$ gives the Frobenius-compatible Cartan--Leray spectral sequence
\[
 E_2^{a,b}=\rH^a(C_3,\rH^b_{\crys}(A/W))
 \Longrightarrow \rH^{a+b}_{\crys}(X/W).
\]
One can equally construct it from the \'etale \v Cech nerve of the lifted torsor and crystalline--de Rham comparison.
Frobenius compatibility comes from crystalline Frobenius on that nerve, so no Frobenius lift of $\cA$ is needed.
The crystalline cohomology algebra of the abelian variety is the exterior algebra on $U\oplus V$.
A diagonal tensor product of a regular module with any $W$-free module is induced.
Moreover, $\wedge^2V\simeq W[C_3]^{\oplus5}$: unordered pairs in each regular basis form free orbits, and the cross tensor product is a sum of three regular modules.
Thus $V$, $U\otimes V$, and $\wedge^2V$ have no positive group cohomology.

It follows that the positive-column terms in total degree three are precisely
\[
 \rH^1(C_3,\wedge^2U),\qquad \rH^2(C_3,U),\qquad \rH^3(C_3,W).
\]
They have finite length and bijective Frobenius.
Every Frobenius-stable submodule and quotient of a finite-length Frobenius-bijective module remains Frobenius-bijective: injectivity on a stable submodule and equality of lengths imply surjectivity there, and the quotient follows.
Therefore their $E_\infty$ subquotients remain Frobenius-bijective.
The positive-column filtration step of $\rH^3_{\crys}(X/W)$ has finite length, while its quotient $E_\infty^{0,3}$ is a submodule of the free module $\rH^3_{\crys}(A/W)^{C_3}$, so this filtration step is exactly the torsion subgroup.
Since bijectivity of Frobenius is preserved under extensions of finite-length modules, Frobenius is bijective on $T$.

Now \cref{lem:bijective-torsion-transverse} gives $S\cap F^1\rH^3_{\dR}(X/k)=0$.
Hodge degeneration and \cref{cor:selective-btt} prove unobstructedness of both classical deformation functors and formal smoothness of forgetting the form.
\end{proof}

\subsection{Comparison with Serre--Tate theory}\label{sec:torsion-serre-tate}
Brantner--Taelman's ordinary theory gives a further interpretation of these examples, beyond their crystalline splitting criterion \cite[Theorem~7.16]{BT}.
Their Serre--Tate theorem applies to a smooth proper geometrically irreducible Bloch--Kato $2$-ordinary variety $Z$ of dimension $d$ with trivial canonical bundle when $\rH^d_{\et}(Z,\mathbb Z_p)$ is torsion-free \cite[Theorem~8.28]{BT}.
It describes the deformation problem by a formal group of multiplicative type, which can contain nonsmooth factors $\mu_{p^n}$; ordinarity alone therefore does not imply unobstructedness \cite[Remark~1.5]{BT}.
Over our algebraically closed field, their description of the classical deformation functor involves
\[
 M_Z=\rH^{d-1}(Z,W\Omega_Z^1)^{F=1},
\]
with coefficient module $\rH^d_{\et}(Z,\mathbb Z_p)$ \cite[Remark~8.30]{BT}; when the latter is free of rank one, a choice of generator identifies $M_Z$ with the character module.
Here $F$ denotes de Rham--Witt Frobenius.

We first check the top-degree hypothesis for both examples: let $Z$ be either $Y$ or $X$, and put $d=\dim Z$.
The invariant volume forms on the abelian covers descend, so $\omega_Z\simeq\cO_Z$ and $h^d(Z,\cO_Z)=1$.
The determinant of the action on the degree-one $3$-adic \'etale cohomology of each cover is one, and rational descent consequently gives
\[
 \dim_{\mathbb Q_3}\rH^d_{\et}(Z,\mathbb Q_3)=1.
\]
Bloch--Kato $1$-ordinarity gives
\[
 \rH^d_{\et}(Z,\mathbb F_3)\otimes_{\mathbb F_3}k
 \simeq\rH^d(Z,\cO_Z)
\]
by \cite[Proposition~8.11]{BT}.
The universal-coefficient injection of $\rH^d_{\et}(Z,\mathbb Z_3)/3$ into $\rH^d_{\et}(Z,\mathbb F_3)$ then shows that $\rH^d_{\et}(Z,\mathbb Z_3)$ is free of rank one.
Thus their Serre--Tate theorem applies to both examples; the fourfold's obstructedness is compatible with the possible nonsmooth finite factors.

For the sixfold, we can also verify smoothness of the Serre--Tate group directly.
Retain the notation $A$, $U$, and $V$ from the proof of \cref{prop:torsion-unobstructed-sixfold}.
On the ordinary abelian cover, the integral Hodge--Witt decomposition and the exterior algebra description of crystalline cohomology give
\[
 \rH^b(A,W\Omega_A^1)\simeq
 \bigwedge^bU\otimes_W V,
 \qquad 0\leq b\leq6,
\]
compatibly with the $C_3$-action and with $F=\bigwedge^b\Phi_U\otimes\Psi_V$ \cite[II, Remark~4.10(a), (4.10.1), and \S~7.1, (7.1.1)]{IllusieDRW}.
In particular, $F$ is bijective on each of these modules.
Since $V\simeq W[C_3]^{\oplus2}$, every displayed module is induced and has vanishing positive group cohomology.
\'Etale descent for de Rham--Witt cohomology therefore gives
\[
 \rH^5(X,W\Omega_X^1)
 \simeq\bigl(\bigwedge^5U\otimes_WV\bigr)^{C_3}.
\]
This is a free $W$-module of rank $2\binom65=12$, with bijective $F$.
Taking $F$-fixed elements over algebraically closed $k$ gives $M_X\simeq\mathbb Z_3^{\oplus12}$ \cite[II, Lemma~5.3]{IllusieDRW}.
Thus \cite[Theorem~8.28 and Remark~8.30]{BT} identifies $\Def_{X/W}$ noncanonically with the formal torus $\widehat{\mathbf G}_{m,W}^{12}$.
This recovers unpolarized unobstructedness.
The selective criterion also gives formal smoothness of $\Def_{(X,\sigma_X)/W}\to\Def_{X/W}$ for the specified symplectic form.
\raggedbottom
\printbibliography[title={References}]
\end{document}